\documentclass[11pt]{amsart}
\usepackage[a4paper,margin=28mm]{geometry}
\usepackage[T1]{fontenc}
\usepackage{lmodern}
\usepackage{amsmath,amssymb,amsthm,mathtools}
\usepackage{microtype}
\usepackage{tikz}
\usetikzlibrary{arrows.meta,decorations.markings,calc}
\usepackage[colorlinks=true,linkcolor=blue,citecolor=blue,urlcolor=blue]{hyperref}
\hypersetup{pdftitle={Positive entropy and asymptotic action on the disk},
            pdfauthor={David Bechara Senior}}

\theoremstyle{plain}
\newtheorem{mainthm}{Theorem}

\newtheorem{maincor}[mainthm]{Corollary}
\newtheorem{theorem}{Theorem}[section]
\newtheorem{proposition}[theorem]{Proposition}
\newtheorem{lemma}[theorem]{Lemma}
\newtheorem{corollary}[theorem]{Corollary}
\theoremstyle{definition}

\newtheorem{mainq}{Question}
\theoremstyle{remark}
\newtheorem{remark}[theorem]{Remark}

\newcommand{\D}{\mathbb D}
\newcommand{\R}{\mathbb R}
\newcommand{\Z}{\mathbb Z}

\newcommand{\Diffc}{\operatorname{Diff}_c(\D,\omega_0)}
\newcommand{\htop}{h_{\mathrm{top}}}
\newcommand{\hB}{h_{\mathrm B}}
\newcommand{\loc}{\mathrm{loc}}
\newcommand{\Irr}{\mathcal I}
\newcommand{\Livsic}{Liv\v{s}ic}
\newcommand{\MC}{\mathcal M}

\numberwithin{equation}{section}

\begin{document}

\title[Positive entropy and asymptotic action]{Positive entropy and asymptotic action on the disk}
\author{David Bechara Senior}
\date{}

\begin{abstract}
For a smooth area-preserving diffeomorphism of the closed disk the asymptotic mean action exists
almost everywhere. We show that if the map has positive topological entropy, the limit fails to
exist on a set of full Bowen entropy in the interior of the disk. This set has measure zero for
every invariant probability measure. Its Hausdorff dimension is strictly greater than one, and
equals two if area has positive metric entropy. No boundary condition is imposed.
%
\end{abstract}

\maketitle

\section{Introduction}\label{sec:intro}

Let $\D=\{(x,y)\in\R^2:x^2+y^2\le1\}$ be the closed unit disk, with area form
$\omega_0=dx\wedge dy$, and let $\varphi$ be a smooth area-preserving diffeomorphism
of $\D$. Smoothness is understood up to the boundary. We write
$\operatorname{Diff}^+(\D)$ for the orientation-preserving diffeomorphisms and
$\Diffc$ for the area-preserving ones that are the identity near $\partial\D$.
Choose an isotopy from the identity to $\varphi$ in $\operatorname{Diff}^+(\D)$ and
denote its homotopy class, with fixed endpoints, by $\Phi=[\{\varphi_t\}]$. Only the
endpoint is required to preserve area. For a primitive $\lambda$ of $\omega_0$,
the \emph{action} $a_{\Phi,\lambda}:\D\to\R$ is the unique function satisfying
\begin{equation}\label{eq:action}
 da_{\Phi,\lambda}=\varphi^*\lambda-\lambda,\qquad
 a_{\Phi,\lambda}(z)=\int_{t\mapsto\varphi_t(z)}\lambda
 \quad (z\in\partial\D).
\end{equation}
The first identity determines the action up to a constant; the boundary path fixes
that constant even when $\varphi$ moves the boundary. When $\varphi\in\Diffc$, the notation
$a_{\varphi,\lambda}$, with the endpoint as subscript, refers to the compactly
supported class; its action vanishes near the boundary. These are the conventions of
\cite[Section~2.1]{ABHS} and, in the compactly supported case, of \cite[Section~2]{BS}.

What makes it possible to take an average is the cocycle condition, namely, if $\Psi$ is a
second isotopy class with area-preserving endpoint, then
\begin{equation}\label{eq:cocycle}
 a_{\Psi\circ\Phi,\lambda}=a_{\Phi,\lambda}+a_{\Psi,\lambda}\circ\varphi .
\end{equation}
Thus, writing $a=a_{\Phi,\lambda}$, the action after $n$ steps and the
\emph{asymptotic mean action} are respectively
\begin{align}
 a_{\Phi^n,\lambda}(z)&=S_na(z):=\sum_{j=0}^{n-1}a(\varphi^j z),
       \label{eq:birkhoff}\\
 a^\infty_\Phi(z)&=\lim_{n\to\infty}\frac{S_na(z)}n ,
       \label{eq:asymptotic}
\end{align}
where the second expression is defined whenever the limit exists. Birkhoff's theorem
gives existence almost everywhere. For a compactly supported isotopy, the
action--winding formula \cite[Theorem~1.1]{BS} also identifies this limit, for
almost every $z$, with the area integral of its asymptotic winding with the other
points of the disk. Integrating in $z$ recovers Fathi's formula for the Calabi invariant \cite{fathi}. Neither statement decides what happens at a prescribed point.

\begin{mainq}\label{q:everywhere}
For which smooth area-preserving diffeomorphisms of the disk does the asymptotic mean action exist at every point?
\end{mainq}

The question is about the map, although the action in \eqref{eq:action} was
defined using two choices. Every other primitive has the form $\lambda+dv$, and
\begin{equation}\label{eq:primitive}
 a_{\Phi,\lambda+dv}-a_{\Phi,\lambda}=v\circ\varphi-v .
\end{equation}
At time $n$ the difference between the two averages is
$(v(\varphi^n z)-v(z))/n$, bounded uniformly on the disk by $2\|v\|_\infty/n$. Changing the isotopy class with the
endpoint fixed has a different effect: each additional positive boundary turn adds
$\int_{\partial\D}\lambda=\pi$ to the one-step action, and hence to every average.
Neither change affects convergence or the difference between two periodic mean
actions \cite[Section~2.1]{ABHS}. At a point $p$ of period $r$ the mean is
\begin{equation}\label{eq:periodic-mean}
 a^\infty_\Phi(p)=\frac{a_{\Phi^r,\lambda}(p)}{r}.
\end{equation}
It is this number, rather than the total action, that allows us to compare orbits
of different periods.

There are no exceptional points on the boundary. Indeed, write
$z=e^{2\pi i\theta}$, let $\widetilde f:\R\to\R$ be the lift of the boundary map
selected by $\Phi$, and denote its translation number by $\rho(\Phi)$. For
$\lambda_0=\tfrac12(x\,dy-y\,dx)$ the boundary value in \eqref{eq:action} is
$a_{\Phi^n,\lambda_0}(z)=\pi(\widetilde f^{\,n}(\theta)-\theta)$. The usual
displacement estimate for a circle homeomorphism,
$|\widetilde f^{\,n}(\theta)-\theta-n\rho(\Phi)|\le1$
\cite[Chapter~11]{KH}, and \eqref{eq:primitive} give
\begin{equation}\label{eq:boundary}
 \frac{a_{\Phi^n,\lambda}}{n}\longrightarrow\pi\rho(\Phi)
 \qquad\text{uniformly on }\partial\D .
\end{equation}
No conjugacy assumption on the boundary dynamics is needed for this boundary statement.

For some maps the limit is known on the whole disk. The first is the time-one map of an
autonomous Hamiltonian $H$ vanishing on $\partial\D$. Its asymptotic action exists at every point
\cite[Proposition~3.3.1 and Remark~3.3.2]{Thesis}; for compactly supported $H$ the resulting
function is also continuous \cite[Proposition~3.3.3]{Thesis}. For the flow isotopy, on a nonconstant
closed trajectory $\gamma_p$ of least flow period $T_p$, one finds
\begin{equation}\label{eq:autonomous-intro}
 a^\infty_{\Phi}(p)=H(p)+\frac{1}{T_p}\int_{\gamma_p}\lambda ,
\end{equation}
where $\gamma_p$ is oriented by the Hamiltonian flow, with the sign convention
\eqref{eq:sign}. Here $p$ need not be periodic for the time-one map.

A different example is a $C^1$ irrational pseudo-rotation whose restriction to the boundary is
$C^1$-conjugate to a rotation. The action averages then converge uniformly to a constant
\cite[Theorem~1.6]{BLP}. Since the disk has area $\pi$, this constant is $\pi\rho(\Phi)$, where
$\rho(\Phi)$ is the same translation number as in \eqref{eq:boundary}. Both classes
of examples have zero topological entropy.

One might expect that a horseshoe would settle the opposite case at once. On the full shift one can
certainly find an orbit with divergent averages for a suitable observable: it suffices to spend
successively longer stretches of time near two fixed points where the observable has different
values. Such an orbit exhibits what Takens calls \emph{historic behaviour} \cite{Takens}. But the
observable in Question~\ref{q:everywhere} is prescribed by the map. Even a nonconstant function
$b=c+u\circ F-u$ on a horseshoe has averages converging uniformly to $c$, since
\[
 \frac{1}{n}\sum_{j=0}^{n-1}b(F^jx)=c+\frac{u(F^nx)-u(x)}{n}.
\]
The question, then, is what prevents the symplectic action from having this form.

The example of Section~\ref{sec:linked} was the starting point of this work.
There we construct a smooth linked twist map $\varphi=T_2\circ T_1$ with a
horseshoe conjugate to the full shift on two symbols. The two fixed points of the horseshoe
$q_1,q_2$ have actions satisfying
\begin{equation}\label{eq:gap-intro}
 a_\varphi(q_2)-a_\varphi(q_1)=\pi\Bigl(a^2+\tfrac34aw+\tfrac{7}{48}w^2\Bigr)>0 ,
\end{equation}
where $a$ is the inner radius of each working annulus and $w$ its width.
Sigmund's theorem \cite[Theorem~4]{Sigmund} then gives
an orbit whose action averages accumulate on exactly the interval between their actions.  This example
suggested asking which part of the computation survives when the radii and twist profiles are no
longer available. The answer is a small rectangle bounded by stable and unstable arcs: its area
forces a difference between periodic mean actions on every transitive horseshoe.

Let $\Irr(\varphi)$ be the set on which the asymptotic mean action fails to exist:
\begin{equation}\label{eq:irregular}
 \Irr(\varphi):=\Bigl\{z\in\D:\frac{1}{n}a_{\Phi^n,\lambda}(z)
                   \ \text{does not converge}\Bigr\}.
\end{equation}
This is an invariant Borel set: it is where the lower and upper limits of the
continuous averages differ, and shifting the starting point by one iterate
changes an average by at most $2\|a\|_\infty/n$. By \eqref{eq:boundary} it lies
in the interior. We write $\htop$ for topological entropy and $\hB$ for Bowen's
entropy of a set that need not be compact (see \S\ref{sec:entropy-size}).

\begin{mainthm}\label{thm:main}
Let $\varphi\in\operatorname{Diff}^+(\D)$ be area-preserving and let $\Phi$ be any homotopy class of
isotopies from the identity to $\varphi$. If $\htop(\varphi)>0$, then $\Irr(\varphi)$ meets
$\operatorname{int}\D$, and more precisely
\begin{equation}\label{eq:strict-limits}
 \liminf_{n\to\infty}\frac{a_{\Phi^n,\lambda}(z)}{n}
 <
 \limsup_{n\to\infty}\frac{a_{\Phi^n,\lambda}(z)}{n}
 \qquad \mbox{for some } z\in\operatorname{int}\D .
\end{equation}
Moreover
\begin{equation}\label{eq:full-entropy}
 \hB\bigl(\varphi,\Irr(\varphi)\bigr)=\htop(\varphi),
\end{equation}
while $\mu\bigl(\Irr(\varphi)\bigr)=0$ for every $\varphi$-invariant Borel probability measure $\mu$.
\end{mainthm}

The entropy statement has a geometric counterpart: Corollary~\ref{cor:dimension} bounds the
Hausdorff dimension of $\Irr(\varphi)$ from below in terms of a positive-entropy measure and its
expanding Lyapunov exponent. The point in \eqref{eq:strict-limits} belongs to the given map;
no perturbation is involved.

\begin{maincor}\label{cor:necessary}
Let $\varphi\in\operatorname{Diff}^+(\D)$ be area-preserving. If the asymptotic action of some
(equivalently, of every) class $\Phi$ from the identity to $\varphi$ exists at every point of $\D$,
then $\htop(\varphi)=0$.
\end{maincor}

The converse implication, from zero entropy to everywhere existence, is treated in the companion
manuscript \cite{inprep}, in preparation, but has simultaneously been proven by Qu, Wang and Yan in \cite{QWY}. It does not follow by setting the entropy equal to zero in
\eqref{eq:full-entropy}: a nonempty set can have zero Bowen entropy.

\subsection*{Parallel work} When this manuscript was to be uploaded, I became aware of the preprint of Qu, Wang and Yan \cite{QWY}, who independently proved that the asymptotic mean action of a \(C^{1+\alpha}\) area-preserving diffeomorphism of the disk exists everywhere if and only if its topological entropy vanishes. Their proof of the positive entropy implication relies on the same geometric observation concerning the action on a horseshoe as the one developed in Section 2 below; see \cite[Lemma 9.1]{QWY}. Our approaches diverge since here we deal with the size of the set on which the asymptotic action fails to exist, both in terms of Bowen entropy and of Hausdorff dimension.

The linked twist example also lets us distinguish the mean over the disk from
the mean on an orbit. We use the action normalization of the Calabi invariant
\cite[Section~2]{ABHS}:
\begin{equation}\label{eq:calabi-definition}
 C(\Phi):=\int_\D a_{\Phi,\lambda}\,\omega_0
         =\int_\D a^\infty_\Phi\,\omega_0 .
\end{equation}
It is independent of the primitive and additive under composition. Because the
disk has area $\pi$, its average action with respect to normalized area is
$C(\Phi)/\pi$. In Section~\ref{sec:calabi} we can prescribe $C(\varphi)$ while
keeping the actions of the two indicated fixed points unchanged. To fix the sign
and the factor of two in that computation, for an area-preserving representative
with velocity field $X_t=\dot\varphi_t\circ\varphi_t^{-1}$ we use
\begin{equation}\label{eq:sign}
 \iota_{X_t}\omega_0=dH_t,\qquad H_t|_{\partial\D}=0 .
\end{equation}
With this convention the two formulas for pointwise and integrated action are
\begin{align}
 a_{\Phi,\lambda}(z)&=\int_0^1 \bigl(\lambda(X_t)+H_t\bigr)(\varphi_t(z))\,dt,
          \label{eq:ham-action}\\
 C(\Phi)&=2\int_0^1\!\int_\D H_t\,\omega_0\,dt .
          \label{eq:calabi-hamiltonian}
\end{align}
See \cite[Propositions~2.6 and~2.7]{ABHS}; for compact support, see also
\cite[Proposition~2.4]{BS}. We write $C(\varphi)$ for the compactly supported class.

\subsection*{Idea of the proof}
Let $F=\varphi^m$ be an iterate of $\varphi$ possessing a horseshoe $K$ which is conjugate to a full
shift on at least two symbols, and put $A:=a_{\Phi^m,\lambda}$, so that $dA=F^*\lambda-\lambda$.
Suppose first that all periodic orbits in $K$ had the same mean action. Subtracting this constant
from $A$, the restriction $A|_K$ would have zero sum on every periodic orbit, and the scalar
\Livsic\ theorem (Theorem~\ref{thm:livsic}) would provide a continuous function $u:K\to\R$ with
\[
A|_K=c+u\circ F-u .
\]
Now choose a small rectangle $R$ in the disk whose four sides are arcs of local stable and unstable
manifolds joining four points of $K$. The line integral of $\lambda$ along a stable arc with
endpoints $x,y$ is the sum
\[
\sum_{j\ge 0}\bigl(A(F^jx)-A(F^jy)\bigr) ,
\]
by Lemma~\ref{lem:holonomy}, and if $A=c+u\circ F-u$ on $K$ this sum telescopes to $u(y)-u(x)$,
because $d(F^jx,F^jy)$ tends to zero exponentially. The same holds for unstable
arcs. Around the rectangle the four endpoint differences then cancel, so that $\int_{\partial
R}\lambda=0$. But Stokes' theorem gives
\[
\int_{\partial R}\lambda=\int_R\omega_0>0 ,
\]
so the supposed equality of all the periodic means is impossible. Only the vertices of the rectangle
need belong to $K$: the arcs lie in the disk, while $u$ is used only on $K$, where it is neither
differentiated nor extended. Florio and Leguil \cite[Section~2.5, Proposition~2.16]{FL} obtain a
related identity for temporal displacement around quadrilaterals in a contact flow.

For the return map on the horseshoe, Sigmund's theorem realizes the segment between
the two periodic orbit measures as the set of limits of empirical measures of a
single point. Integrating the return action $A$ along that segment gives the
interval between the two periodic means. To pass back to $\varphi$, we only need
to control the times between two successive returns. With
$a=a_{\Phi,\lambda}$, $n=mk+r$, $k\ge1$ and $0\le r<m$, the omitted tail of the
sum in \eqref{eq:birkhoff} gives the uniform estimate
\begin{equation}\label{eq:return-error}
 \left|\frac{S_na(z)}{n}-\frac{S_{mk}a(z)}{mk}\right|
 \le \frac{2r\|a\|_\infty}{n}.
\end{equation}
The $k$-step average for $\Phi^m$ is exactly $m$ times the $mk$-step average for
$\Phi$. Thus $\Irr(\varphi^m)=\Irr(\varphi)$; the lower and upper limits are
multiplied by $m$. For full entropy we apply Thompson's theorem on the entire
return horseshoe, then use Katok's approximation theorem to take its entropy
per iterate arbitrarily close to $\htop(\varphi)$.

\subsection*{Comparison with the asymptotic Maslov index}
There is a closely related question for the torsion of a surface diffeomorphism: does the mean
rotation of a tangent vector under the differential exist along a given orbit? In Chapter~4 of her
thesis \cite{Flo19}, Florio considers a horseshoe associated with a transverse homoclinic orbit of a
hyperbolic periodic point. In her coding, write $h(x)_i\in\{0,1\}$ for the successive symbols of
$x$, and $T$ for the return time of the horseshoe. Her finite-time estimate
\cite[Proposition~4.4.1]{Flo19} takes the form
\[
 \operatorname{Torsion}_{nT}(f,x,e_x^u)
   =\frac{k}{N}+\Delta\,\frac{1}{n}\sum_{i=1}^n h(x)_i
      +O\!\left(\frac{1}{nT}\right).
\]
Here $k/N$ is the torsion of the periodic orbit, $e_x^u$ is an unstable unit tangent vector, and
$\Delta$ is determined by the homoclinic angle variation and the return time. If $\Delta\ne0$, the
limit exists exactly when the frequency of the symbol $1$ has a limit. If $\Delta=0$, the estimate
instead gives the same limiting torsion at every point of this horseshoe. Florio also proves that,
on the disk or the closed annulus, everywhere existence of torsion implies zero entropy for smooth
maps in her setting \cite[Corollary~E]{Flo19}.

In both arguments distinct periodic means are what allow orbit averages to diverge. For the action there is
no angle coefficient to compute: on each transitive horseshoe the area identity itself supplies two
periodic means which differ. Nor do we need an affine formula in the symbols for the action.

Section~\ref{sec:rectangle} proves the geometric obstruction: on a horseshoe,
the action cannot be cohomologous to a constant. Sections~\ref{sec:inputs}
and~\ref{sec:entropy} turn this fact into the entropy and dimension conclusions.
The reader who prefers to start with an explicit map can begin with the linked
twists in Section~\ref{sec:linked}. We return to winding in Section~\ref{sec:winding},
where the finite-time estimate \eqref{eq:finite-winding} shows what fails in the
action--winding formula at each irregular point.

\subsection*{Acknowledgments}
I thank Barney Bramham for suggesting the linked twist example, and Abror Pirnapasov, Urs Fuchs and
Patrice Le Calvez for valuable conversations. 

\subsection*{AI.cknowledgments}
I used LLMs both in developing the ideas and writing this note. ChatGPT indeed suggested the use of the scalar \Livsic\ theorem which is one of the key ingredients to the proof.

\section{The symplectic obstruction}\label{sec:rectangle}

Our first task is to rule out a continuous function $u$ on a horseshoe for which
the action has the form $c+u\circ F-u$. The argument is local: all it will use
about the action is its differential. Let $F$ be a smooth area-preserving
diffeomorphism of $\D$ and let $A:\D\to\R$ satisfy
\begin{equation}\label{eq:local-exact}
 dA=F^*\lambda-\lambda,\qquad d\lambda=\omega_0 .
\end{equation}
The function $A$ is determined by \eqref{eq:local-exact} up to an additive constant, and we do not
normalize it: none of the statements below is affected by the choice of the constant, since only
differences $A(y)-A(x)$ and sums along the vertices of a closed curve occur. In the application
$F=\varphi^m$ and $A=a_{\Phi^m,\lambda}$.

A \emph{horseshoe} for $F$ is a compact $F$-invariant subset $K\subset\operatorname{int}\D$ which is
hyperbolic of saddle type, locally maximal, and whose local stable and unstable sections are Cantor
sets, that is nonempty compact perfect totally disconnected sets; we refer to \cite[Chapter~6]{KH}
for the basic theory. All the horseshoes used in the entropy argument are conjugate to full shifts
on at least two symbols, but the conclusion about periodic points in \S\ref{sec:inputs} holds for
every transitive horseshoe of positive entropy.

\subsection{An embedded rectangle}

Let $K$ be a hyperbolic set of saddle type for $F$, contained in the interior of $\D$. On a surface the hyperbolic splitting
\[
T_x\D=E^s_x\oplus E^u_x ,\qquad x\in K ,
\]
is a splitting into one-dimensional subspaces, stable and unstable respectively, which depend
continuously on $x$ and are invariant under $DF$. There are constants $C>0$ and $\vartheta\in(0,1)$
such that
\[
\|DF^nv^s\|\le C\vartheta^n\|v^s\|,\qquad
\|DF^{-n}v^u\|\le C\vartheta^n\|v^u\| ,
\]
for $n\ge 0$, $v^s\in E^s$ and $v^u\in E^u$. The stable manifold theorem supplies, for small
$\varepsilon>0$, embedded arcs $W^s_\varepsilon(x)$ and $W^u_\varepsilon(x)$ through $x\in K$,
tangent to $E^s$ and $E^u$ respectively, which are contracted by the forward and by the backward
iterates uniformly, in the sense that the length of $F^n$ of a subarc of a stable arc is bounded by
$C\vartheta^n$ times its length, and analogously for unstable arcs and negative iterates. Local
maximality provides the local product structure: for $x,y\in K$ which are sufficiently close, the
set
\begin{equation}\label{eq:bracket}
 W^s_{\varepsilon}(x)\cap W^u_{\varepsilon}(y)
\end{equation}
consists of exactly one point $[x,y]$, which belongs to $K$. All these facts are standard, and we
shall use them in the following form.

\begin{lemma}[Product coordinates]\label{lem:product-coords}
Fix $x_0\in K$. There are local coordinates about $x_0$ and a number $0<\kappa<1$ in which short
local stable and unstable arcs through nearby points of $K$ are respectively graphs $s=\sigma(t)$
and $t=\upsilon(s)$, with
\[
 |\sigma'|\le\kappa,\qquad |\upsilon'|\le\kappa .
\]

\end{lemma}

\begin{proof}
Choose coordinates $(s,t)$ in the disk which make $E^s_{x_0}$ vertical and $E^u_{x_0}$ horizontal.
The local stable and unstable arcs depend continuously in the $C^1$ topology on their base point in
$K$. Thus, after shortening the arcs and restricting the base points to a smaller neighbourhood,
their tangent vectors satisfy, respectively,
\[
 |v_s|\le\kappa |v_t|,\qquad |v_t|\le\kappa |v_s|
\]
for some $\kappa<1$. On a stable arc the $t$-coordinate can therefore be used as a parameter: its
tangent in this parameter is $(\sigma'(t),1)$, giving the first inequality. The unstable case
follows by using $s$ as parameter. This argument uses tangent directions to the actual arcs
throughout the chart; the invariant splitting itself is only defined on $K$.

\end{proof}

\begin{lemma}[The rectangle]\label{lem:rectangle}
A horseshoe contains four distinct points $x_0,x_1,x_2,x_3$ joined, in this cyclic order, by arcs
$\gamma^s_{x_0x_1}$, $\gamma^u_{x_1x_2}$, $\gamma^s_{x_2x_3}$ and $\gamma^u_{x_3x_0}$ of local
stable and unstable manifolds, which form an embedded piecewise $C^1$ Jordan curve in
$\operatorname{int}\D$. It bounds a disk $R$ with nonempty interior, and with the positive boundary
orientation
\begin{equation}\label{eq:rectangle-area}
 \int_{\partial R}\lambda=\int_R\omega_0>0 .
\end{equation}
\end{lemma}

\begin{proof}
Fix a small product neighbourhood in the chart of Lemma~\ref{lem:product-coords}, and a point
$x_0\in K$ in that neighbourhood. Its local stable and unstable sections are Cantor sets, so neither
has an isolated point. Choose
\[
 x_1\in K\cap W^s_\varepsilon(x_0)\setminus\{x_0\},
 \qquad
 x_3\in K\cap W^u_\varepsilon(x_0)\setminus\{x_0\}
\]
as close to $x_0$ as necessary, with no restriction on their relative distances. The fourth vertex
is $x_2=[x_3,x_1]$: it is on the stable arc through $x_3$ and the unstable arc through $x_1$. By
continuity of the bracket all four vertices and the short joining subarcs lie in the chart.

Let us check that the four sides form a simple curve. A stable graph $s=\sigma(t)$ and an unstable
graph $t=\upsilon(s)$ meet at most once. Indeed, if there were two intersections, their coordinate
differences would satisfy
\[
 |\Delta s|\le\kappa |\Delta t|\le\kappa^2|\Delta s|.
\]
Both differences must vanish. In the product neighbourhood the local stable arcs form disjoint
leaves. Those through $x_0$ and $x_3$ are distinct: a single stable leaf would meet the unstable
graph through $x_0$ twice. The unstable leaves through $x_0$ and $x_1$ are distinct for the same
reason. Each of the four pairs consisting of one leaf of either kind meets at its prescribed vertex.
It follows that all four vertices are distinct and the joining subarcs meet only at consecutive
endpoints.

The Jordan curve theorem now gives a bounded component with nonempty interior, whose closure we
denote by $R$. The curve lies in a coordinate disk in $\operatorname{int}\D$ and bounds a disk
there. Orient it positively, choosing a stable side as the first side; with the corresponding cyclic
numbering of the vertices, Stokes' theorem gives
\[
 \int_{\partial R}\lambda=\int_R d\lambda=\int_R\omega_0>0 .
\]

\end{proof}

Only the four vertices of the rectangle are required to belong to $K$; its sides and its interior
generally do not. Moreover, different local arcs may be pieces of the same global stable or unstable
manifold, and the argument above does not assert anything about the disjointness of global
manifolds.

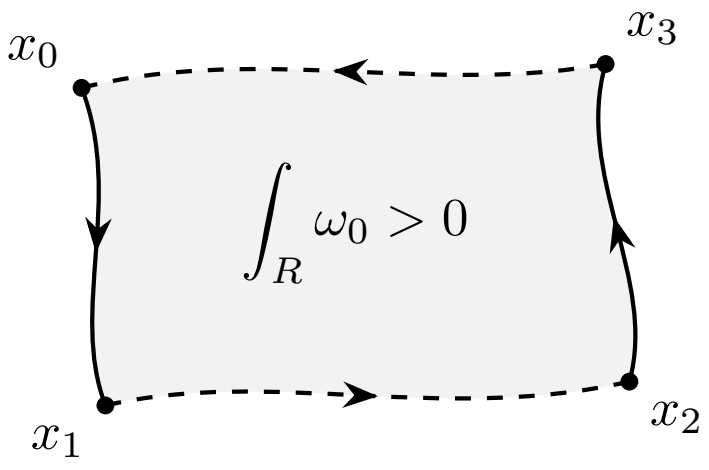
\begin{figure}[ht]
\centering
\begin{tikzpicture}[scale=1.05,
 every node/.style={font=\small},
 oriented/.style={postaction={decorate},decoration={markings,
 mark=at position 0.52 with {\arrow{Stealth}}}}]
\coordinate (x0) at (0,2);
\coordinate (x1) at (.15,0);
\coordinate (x2) at (3.45,.15);
\coordinate (x3) at (3.3,2.15);
\fill[black!5] (x0) .. controls (.27,1.3) and (-.08,.6) .. (x1)
 .. controls (1.2,.24) and (2.25,-.12) .. (x2)
 .. controls (3.63,.8) and (3.1,1.45) .. (x3)
 .. controls (2.2,1.95) and (1.1,2.28) .. cycle;
\draw[thick,oriented] (x0) .. controls (.27,1.3) and (-.08,.6) .. (x1);
\draw[thick,dashed,oriented] (x1) .. controls (1.2,.24) and (2.25,-.12) .. (x2);
\draw[thick,oriented] (x2) .. controls (3.63,.8) and (3.1,1.45) .. (x3);
\draw[thick,dashed,oriented] (x3) .. controls (2.2,1.95) and (1.1,2.28) .. (x0);
\foreach \p in {x0,x1,x2,x3} {\fill (\p) circle (1.6pt);}
\node[above left] at (x0) {$x_0$};
\node[below left] at (x1) {$x_1$};
\node[below right] at (x2) {$x_2$};
\node[above right] at (x3) {$x_3$};
\node at (1.72,1.15) {$\displaystyle\int_R\omega_0>0$};
\end{tikzpicture}
\caption{An ambient symplectic rectangle. Solid sides are local stable
arcs and dashed sides are local unstable arcs. Only the vertices are
required to lie in the horseshoe.}
\label{fig:rectangle}
\end{figure}

\subsection{Action sums reconstruct arc integrals}

The next lemma is the analytic heart of the argument: along a stable or an unstable arc, the
integral of $\lambda$ is a series of values of the action, and the convergence of that series is
exponential.

\begin{lemma}\label{lem:holonomy}
Orient the arcs from $x$ to $y$. For sufficiently short local stable and unstable arcs with endpoints in $K$,
\begin{align}
 \int_{\gamma^s_{xy}}\lambda
 &=\sum_{j=0}^\infty\bigl(A(F^jx)-A(F^jy)\bigr),
 \label{eq:stable-sum}\\
 \int_{\gamma^u_{xy}}\lambda
 &=\sum_{j=1}^\infty\bigl(A(F^{-j}y)-A(F^{-j}x)\bigr),
 \label{eq:unstable-sum}
\end{align}
and both series converge absolutely.
\end{lemma}

\begin{proof}
Summing the pullbacks of \eqref{eq:local-exact} by $F^j$, $0\le j<n$, gives a telescoping sum:
\[
d(S_nA)=(F^n)^*\lambda-\lambda ,
\]
so for every piecewise $C^1$ arc $\gamma$ from $x$ to $y$,
\begin{equation}\label{eq:arc-exactness}
 \int_{F^n\gamma}\lambda-\int_\gamma\lambda
 =S_nA(y)-S_nA(x) .
\end{equation}
Let $\gamma=\gamma^s_{xy}$ be a local stable arc. The stable arcs contract exponentially under
forward iteration, so $\operatorname{length}(F^n\gamma)\le
C\vartheta^n\operatorname{length}(\gamma)$ tends to zero, and since $\lambda$ is bounded on the
compact disk, $\int_{F^n\gamma}\lambda$ tends to zero as well. Letting $n\to\infty$ in
\eqref{eq:arc-exactness} gives \eqref{eq:stable-sum}. For absolute convergence, note that $A$ is
$C^1$ on the compact disk and hence Lipschitz: if $L$ is a Lipschitz constant for $A$ on $\D$, then
\[
|A(F^jx)-A(F^jy)|\le L\,d(F^jx,F^jy)\le LC\vartheta^j\operatorname{length}(\gamma) ,
\]
because two points of a common local stable arc are separated by no more than the length of the
subarc joining them, and that length decays geometrically.

For an unstable arc, apply \eqref{eq:arc-exactness} to $F^{-n}\gamma$ instead, which gives
\[
\int_\gamma\lambda-\int_{F^{-n}\gamma}\lambda
=\sum_{j=1}^n\bigl(A(F^{-j}y)-A(F^{-j}x)\bigr) .
\]
Backward contraction makes $\int_{F^{-n}\gamma}\lambda$ tend to zero, and the same Lipschitz
estimate proves absolute convergence.
\end{proof}

Following the notation of the lemma, we write
\[
H^s_A(x,y):=\int_{\gamma^s_{xy}}\lambda ,\qquad H^u_A(x,y):=\int_{\gamma^u_{xy}}\lambda
\]
for the integrals along the local arcs joining two sufficiently close points of $K$. With this
notation, the rectangle of Lemma~\ref{lem:rectangle} gives
\begin{equation}\label{eq:cycle-area}
 \begin{split}
 &H^s_A(x_0,x_1)+H^u_A(x_1,x_2)
 +H^s_A(x_2,x_3)+H^u_A(x_3,x_0)\\
 &\hspace{30mm}=\int_{\partial R}\lambda=\int_R\omega_0>0 .
 \end{split}
\end{equation}
The series on the left can be read from the values of $A$ along the forward or backward orbits of
the four vertices, all of which stay in $K$. The right-hand side is the area of a region in the
ambient disk.

\begin{proposition}[Symplectic obstruction]\label{prop:obstruction}
Let $K$ be a horseshoe for $F$ and let $A$ satisfy \eqref{eq:local-exact}. There is no constant
$c\in\R$ and no continuous function $u:K\to\R$ such that
\begin{equation}\label{eq:cohomology}
 A|_K=c+u\circ F-u .
\end{equation}
\end{proposition}

\begin{proof}
Assume that such $c$ and $u$ exist and consider the rectangle of Lemma~\ref{lem:rectangle}. For
stable endpoints, the partial sums appearing in \eqref{eq:stable-sum} are
\[
\sum_{j=0}^{n-1}\bigl(A(F^jx)-A(F^jy)\bigr)
=u(F^nx)-u(F^ny)-u(x)+u(y) ,
\]
after cancelling the constant $c$ and telescoping. The distance $d(F^nx,F^ny)$ tends to zero,
whether or not either orbit converges. Since $u$ is uniformly continuous on $K$, these partial sums
tend to $u(y)-u(x)$. For unstable endpoints the partial sums in \eqref{eq:unstable-sum} are
\[
\sum_{j=1}^{n}\bigl(A(F^{-j}y)-A(F^{-j}x)\bigr)
=u(y)-u(x)-u(F^{-n}y)+u(F^{-n}x) ,
\]
which again tend to $u(y)-u(x)$, by backward contraction and uniform continuity. Therefore every
oriented side integral equals the difference $u(\mbox{final point})-u(\mbox{initial point})$, and
the four differences sum to
\[
\bigl(u(x_1)-u(x_0)\bigr)+\bigl(u(x_2)-u(x_1)\bigr)
+\bigl(u(x_3)-u(x_2)\bigr)+\bigl(u(x_0)-u(x_3)\bigr)=0 ,
\]
contrary to \eqref{eq:cycle-area}.
\end{proof}

\begin{remark}\label{rem:symplectic}
The transfer function in \eqref{eq:cohomology} would be defined only on $K$. That suffices: the
series in Lemma~\ref{lem:holonomy} sample $A$ only at iterates of the vertices. It is the equality
with the integral along an ambient arc that connects those values to an area. In higher symplectic
dimension, a loop made of stable and unstable arcs need not enclose nonzero symplectic area.
\end{remark}

\section{The hyperbolic inputs}\label{sec:inputs}

In this section we collect the three facts from hyperbolic dynamics which the proof of
Theorem~\ref{thm:main} uses. The first one, the scalar \Livsic\ theorem, is what transfers the
information about periodic actions to the cohomological equation \eqref{eq:cohomology}; the second,
Katok's horseshoe approximation theorem, produces horseshoes of almost maximal entropy; the third is
its adaptation to the case of a map of the disk, in which the horseshoe has to be found in the
interior.

\begin{theorem}[Scalar \Livsic\ theorem]\label{thm:livsic}
Let $F$ be a smooth diffeomorphism of a manifold and let $K$ be a compact locally maximal transitive
hyperbolic set. If $b:K\to\R$ is H\"older and
\[
\sum_{j=0}^{r-1}b(F^jp)=0
\qquad \mbox{whenever } p\in K \mbox{ and } F^rp=p ,
\]
then $b=u\circ F-u$ for a H\"older function $u:K\to\R$. The converse follows by telescoping.
\end{theorem}

For a proof we refer to \cite[Theorem~1.1]{Kalinin}, whose compact-metric closing hypothesis
explicitly includes locally maximal hyperbolic sets (see pp.~1026--1027 of that paper). The
deduction of the scalar statement from the matrix one is worth recalling, since it also explains
what a transfer function is. Apply the multiplicative theorem to the $1\times 1$ cocycle $\mathcal
A:K\to GL(1,\R)$ defined by $\mathcal A(x):=e^{b(x)}$. Its products over periodic orbits are the
numbers $\exp\bigl(\sum_{j<r}b(F^jp)\bigr)$, which equal $1$ by hypothesis, so there is a H\"older
function $V:K\to\R\setminus\{0\}$ with
\[
\mathcal A(x)V(x)=V(Fx) ,
\]
that is $V(Fx)=e^{b(x)}V(x)$. Such a $V$ is called a \emph{transfer function}: it expresses the
cocycle as the quotient $V(Fx)/V(x)$ of its values at successive points. Replacing $V$ by $|V|$ we
may assume $V>0$, and then $u:=\log V$ is H\"older and satisfies $u\circ F-u=b$. Note that neither
an ambient Anosov hypothesis nor a manifold structure on $K$ is required, so the theorem can be
applied directly to a horseshoe without any assumption on the global dynamics.

\begin{corollary}\label{cor:periodic}
Let $K$ be a nontrivial transitive horseshoe of $F$, and let $A$ be a smooth function on $\D$
satisfying \eqref{eq:local-exact}, that is the symplectic action of some class from the identity to
$F$, up to an additive constant. Then there exist periodic points $p,q\in K$ of periods $r,s$ with
different mean values:
\begin{equation}\label{eq:periodic-gap-general}
 \frac1r S_rA(p)\ne\frac1s S_sA(q) ,
 \qquad F^rp=p,\quad F^sq=q .
\end{equation}
\end{corollary}

\begin{proof}
Assume the contrary, namely that all periodic means of $A$ on $K$ are equal to some constant $c$.
Since $A$ is smooth on the disk, its restriction to $K$ is Lipschitz, and $A|_K-c$ has zero sum on
every periodic orbit of $K$. Theorem~\ref{thm:livsic} then provides a continuous function $u:K\to\R$
with $A|_K=c+u\circ F-u$, contradicting Proposition~\ref{prop:obstruction}.
\end{proof}

For nonconvergence it suffices to find one such pair; neither their periods nor the size of the gap
need be prescribed. For full entropy, on the other hand, we must be able to make the same argument
on horseshoes whose entropy approaches that of the disk map.

\begin{theorem}[Horseshoe approximation, measure form]\label{thm:katok}
Let $f$ be a smooth diffeomorphism of a closed surface and let $\mu$ be a hyperbolic ergodic
$f$-invariant probability measure with $h_\mu(f)>0$. For every $\epsilon>0$ there exist $m\ge 1$ and
a compact locally maximal hyperbolic set $K$ for $f^m$, conjugate to the full two-sided shift on
finitely many symbols, such that
\begin{equation}\label{eq:measure-horseshoe}
 \frac1m\htop(f^m|_K)>h_\mu(f)-\epsilon .
\end{equation}
If $\epsilon<h_\mu(f)$ the alphabet has at least two symbols.
\end{theorem}

We use the smooth version of Katok's horseshoe approximation theorem, as developed in
\cite[Supplement~S.5]{KH}. A detailed measure-theoretic formulation, together with the construction
of the full shift, is given in \cite[Theorem~1, hypothesis~(A1) and Section~3]{Gelfert}; the
correction \cite{GelfertCorrection} sharpens the dominated splitting requirement in hypothesis (A2),
while the smooth hypothesis (A1) is the one used here. Katok's original statement
\cite[Corollary~4.3]{Katok} supplies the qualitative surface implication, that is the existence of a
horseshoe; the entropy approximation \eqref{eq:measure-horseshoe} is what we need for the identity
\eqref{eq:full-entropy}.

\begin{lemma}[Interior horseshoes]\label{lem:interior}
Let $\varphi\in\operatorname{Diff}^+(\D)$ be area-preserving with $\htop(\varphi)>0$. For every
$\epsilon\in(0,\htop(\varphi))$ there exist $m\ge 1$ and a horseshoe $K\subset\operatorname{int}\D$
for $F=\varphi^m$, conjugate to a full shift on at least two symbols, such that
\begin{equation}\label{eq:entropy-approximation}
 \frac1m\htop(F|_K)>\htop(\varphi)-\epsilon .
\end{equation}
\end{lemma}

\begin{proof}
Choose a smooth isotopy from the identity to $\varphi$, extend its time-dependent velocity field,
which is tangent to $\partial\D$, to a smooth time-dependent vector field on the plane, and multiply
the extension by a compactly supported cutoff which is one on $\D$. The time-one map of the
resulting flow extends across infinity to a smooth diffeomorphism $f$ of the sphere extending
$\varphi$. Tangency of the original field at the unit circle and uniqueness of solutions of the ODE
keep $\D$ and its interior invariant under $f$.

By the variational principle and ergodic decomposition, there is a $\varphi$-invariant ergodic measure $\mu$ with
\[
h_\mu(\varphi)>\htop(\varphi)-\epsilon/2>0 .
\]
The restriction of $\varphi$ to $\partial\D$ is a circle homeomorphism, hence has zero entropy, so
$\mu(\partial\D)=0$. We regard $\mu$ as an $f$-invariant measure on the sphere. Ruelle's inequality
gives a positive Lyapunov exponent, and since $\varphi$ preserves $\omega_0$ the two exponents of
any invariant measure in the disk sum to zero; hence both exponents are nonzero and $\mu$ is a
hyperbolic measure for $f$.

Apply Theorem~\ref{thm:katok} with error $\epsilon/2$. We explain why the horseshoe may be taken in
the interior even if the support of $\mu$ meets the boundary. Since $\mu(\operatorname{int}\D)=1$,
choose a nonnegative continuous function $g$ supported in the interior with $\int g\,d\mu>0$. In
Gelfert's approximation theorem \cite[Theorem~1]{Gelfert}, one may also require that every invariant
probability measure on the union of the iterates of the return horseshoe be arbitrarily close to
$\mu$ in the weak topology. In particular we may require that each such measure have positive
integral of $g$. If that compact invariant union met the complement of $\operatorname{int}\D$, their
intersection would be nonempty, compact and invariant, since $f$ preserves the interior in both time
directions. An invariant probability measure on the intersection would integrate $g$ to zero, a
contradiction. Thus the return horseshoe and all its intermediate iterates lie in the interior. The
estimate \eqref{eq:measure-horseshoe} gives \eqref{eq:entropy-approximation}.
\end{proof}

Note that the argument does not require the support of $\mu$ to be away from the boundary; the only
point of the extension to the sphere is to be able to quote a theorem about diffeomorphisms of
closed surfaces.

\subsection{The interval between two periodic means}\label{sec:interval}

Fix a horseshoe $K\subset\operatorname{int}\D$ on which the return map
$F=\varphi^m$ is conjugate to a full shift on at least two symbols, and write
$A=a_{\Phi^m,\lambda}$. By Corollary~\ref{cor:periodic} there are periodic
points $p,q\in K$ with different mean actions for $F$. For a point $p$ of
$F$-period $r$, write $\mu_p=r^{-1}\sum_{j=0}^{r-1}\delta_{F^jp}$ for its
orbit measure and $\alpha_p=\int_K A\,d\mu_p$ for its mean action per return.
Use the same notation for $q$, and order the points so that $\alpha_p<\alpha_q$.
We shall find a single orbit whose return averages accumulate on precisely
$[\alpha_p,\alpha_q]$.

For $z\in K$, let $V_F(z)$ be the set of weak-* accumulation points of its
empirical measures
\[
 \eta_n(z)=\frac{1}{n}\sum_{j=0}^{n-1}\delta_{F^jz}.
\]
Sigmund's theorem \cite[Theorem~4, p.~291]{Sigmund} says that for a map with
the periodic specification property every nonempty compact connected set of
invariant probability measures occurs as $V_F(z)$ for some $z$. It applies to
$F|_K$: in the full shift, finitely many prescribed words separated by
sufficiently long gaps can be placed in one periodic sequence. Apply the theorem
to the segment joining the two orbit measures. This gives $z\in K$ such that
\[
 V_F(z)=\{(1-t)\mu_p+t\mu_q:0\le t\le1\}.
\]
The return average at time $n$ is $\int_K A\,d\eta_n(z)$. Integration against
$A$ is weak-* continuous, so every number between $\alpha_p$ and $\alpha_q$
is a subsequential limit. There are no others: along any subsequence on which
the averages converge, compactness of the space of probabilities on $K$ gives
a further subsequence on which the empirical measures converge.

For the original map the unit of time changes. The cocycle identity gives
\[
 \frac{a_{\Phi^{mn},\lambda}(z)}{mn}
 =\frac{1}{m}\int_K A\,d\eta_n(z).
\]
By \eqref{eq:return-error} the intervening times introduce no new limits.
Thus, with $\operatorname{Acc}$ denoting the set of subsequential limits,
\begin{equation}\label{eq:action-interval}
 \operatorname{Acc}_{n\to\infty}\frac{a_{\Phi^n,\lambda}(z)}{n}
 =\left[\frac{\alpha_p}{m},\frac{\alpha_q}{m}\right]
 =\bigl[a^\infty_\Phi(p),a^\infty_\Phi(q)\bigr].
\end{equation}
Indeed, if $p$ has $F$-period $r$, then $\varphi^{mr}(p)=p$, and
\eqref{eq:periodic-mean} gives $a^\infty_\Phi(p)=a_{\Phi^{mr},\lambda}(p)/(mr)
=\alpha_p/m$; likewise for $q$. If $\htop(\varphi)>0$,
Lemma~\ref{lem:interior} supplies such a horseshoe. Since the interval in
\eqref{eq:action-interval} is nondegenerate, this proves
\eqref{eq:strict-limits} in Theorem~\ref{thm:main}.

\subsection{Full Bowen entropy}\label{sec:entropy-size}

Equation~\eqref{eq:action-interval} concerns one orbit on a given horseshoe.
We now consider all the points of that horseshoe where the action averages fail
to converge. The appropriate entropy is Bowen's \cite{Bowen}: no nonempty
compact invariant subset can lie in $\Irr(\varphi)$, since it would support an
invariant probability measure, and every such measure gives $\Irr(\varphi)$
measure zero.

Let $f:X\to X$ be a continuous map of a compact metric space and, for $x\in X$, $n\ge 1$ and $\delta>0$, let
\[
B_n^f(x,\delta):=\{y\in X : d(f^jx,f^jy)<\delta \mbox{ for } 0\le j<n\}
\]
be the Bowen ball of length $n$ and radius $\delta$ around $x$. For $Z\subset X$ and $s\ge 0$ put
\[
M(Z,s,\delta,N):=\inf\Bigl\{\sum_i e^{-sn_i} \ :\ Z\subset\bigcup_iB^f_{n_i}(x_i,\delta),\ n_i\ge N\Bigr\} ,
\]
where countable covers by balls of possibly different lengths are allowed. Then
\[
\hB(f,Z):=\lim_{\delta\downarrow 0}\ \inf\bigl\{s\ge 0 : \lim_{N\to\infty}M(Z,s,\delta,N)=0\bigr\}
\]
is the Bowen entropy of $Z$. For a compact invariant $Z$ it coincides with the topological entropy
$\htop(f|_Z)$ \cite{Bowen}. It is monotone with respect to inclusion, and for every integer $m\ge 1$
\begin{equation}\label{eq:bowen-iterate}
 \hB(f^m,Z)=m\,\hB(f,Z) .
\end{equation}
No invariance of $Z$ is needed for \eqref{eq:bowen-iterate}. Indeed, an $f$-Bowen ball of length $n$
is contained in an $f^m$-Bowen ball of length $\lfloor n/m\rfloor$ with the same radius, and the
rounding changes the weights $e^{-sn}$ only by a bounded factor; conversely, if $\eta>0$ is such
that $d(x,y)<\eta$ implies $d(f^rx,f^ry)<\delta$ for $0\le r<m$, then an $f^m$-Bowen ball of length
$k$ and radius $\eta$ is contained in an $f$-Bowen ball of length $mk$ and radius $\delta$. These
two comparisons between covers give \eqref{eq:bowen-iterate}.

For a compact invariant $K$ and a subset $Z\subset K$, the entropy of $Z$ is the same whether it is
computed in $K$ or in the ambient space. Indeed, for each ambient Bowen ball meeting $Z$ choose its
centre in the intersection with $Z$: the same length and twice the radius then cover the same
portion of $Z$, and the reverse comparison is immediate. We shall use this remark with $K$ a
horseshoe in the disk.

For a continuous map $f$ with specification and a continuous observable $b$,
Thompson's theorem \cite[Theorem~2.1]{Thompson} gives full Bowen entropy to the
set of points at which the averages of $b$ do not converge, provided two
invariant probability measures have different integrals of $b$. Here the potential defining the pressure is identically zero.

\begin{proof}[Completion of the proof of Theorem~\ref{thm:main}]
Given $0<\epsilon<\htop(\varphi)$, choose the return horseshoe $K$ and
$F=\varphi^m$ from Lemma~\ref{lem:interior}, so that
$m^{-1}\htop(F|_K)>\htop(\varphi)-\epsilon$. By Corollary~\ref{cor:periodic}, this horseshoe carries two periodic orbit
measures with distinct integrals of $A=a_{\Phi^m,\lambda}$. Thompson's theorem applied to $F|_K$ and $A|_K$ gives
\[
 \hB\!\left(F|_K,\left\{x\in K:
 \frac1n\sum_{j=0}^{n-1}A(F^jx)\ \text{does not converge}\right\}\right)
 =\htop(F|_K).
\]
By \eqref{eq:birkhoff} the return averages divided by $m$ are the original averages
at times $mn$. Hence \eqref{eq:return-error} identifies the set on the left with
$\Irr(\varphi)\cap K$. The ambient comparison,
the iteration formula \eqref{eq:bowen-iterate} and the monotonicity of $\hB$ now give
\[
\hB\bigl(\varphi,\Irr(\varphi)\bigr)
\ge\frac1m\hB\bigl(F,\Irr(\varphi)\cap K\bigr)
=\frac1m\htop(F|_K)>\htop(\varphi)-\epsilon .
\]
Letting $\epsilon\downarrow 0$ we obtain $\hB(\varphi,\Irr(\varphi))\ge\htop(\varphi)$, and the
reverse inequality follows from $\Irr(\varphi)\subset\D$ and from $\hB(\varphi,\D)=\htop(\varphi)$.
Birkhoff's theorem applied to \eqref{eq:birkhoff} gives the assertion about invariant
measures, and \eqref{eq:boundary} excludes boundary points.
\end{proof}

\subsection{How large is the irregular set in Hausdorff dimension?}\label{sec:dimension}

Two points on the same stable arc have the same asymptotic behaviour in forward time. This
observation gives a dimension estimate that is not apparent from Bowen entropy alone. We measure
Hausdorff dimension in the Euclidean metric of the disk.

\begin{corollary}\label{cor:dimension}
Let $\mu$ be an ergodic invariant probability measure with $h_\mu(\varphi)>0$, and let $\chi^+(\mu)$
be its positive Lyapunov exponent per iterate. Then
\begin{equation}\label{eq:dimension}
 \dim_{\rm H}\Irr(\varphi)\ \ge\ 1+\frac{h_\mu(\varphi)}{\chi^+(\mu)} .
\end{equation}
In particular, if $\htop(\varphi)>0$, then $\dim_{\rm H}\Irr(\varphi)>1$. If normalized area has
positive metric entropy, then $\dim_{\rm H}\Irr(\varphi)=2$.
\end{corollary}

\begin{proof}
First fix an interior return horseshoe $K$ for $F=\varphi^m$, conjugate to a full shift on at least
two symbols. Write $d^u(K)$ for the Hausdorff dimension of $K\cap W^u_{\loc}(x)$; it is independent
of $x\in K$. We claim that
\begin{equation}\label{eq:dim-sat}
 \dim_{\rm H}\Irr(\varphi)\ge 1+d^u(K).
\end{equation}
Indeed, the return action $A=a_{\Phi^m,\lambda}$ is smooth and has two different periodic means on
$K$, by Corollary~\ref{cor:periodic}. Its irregular set therefore has full dimension $d^u(K)$ on a
local unstable slice. Here we use the theorem of Barreira and Schmeling for a \emph{prescribed}
H\"older observable: on the shift take the ratio denominator to be $1$ and use the unstable
expansion as the geometric weight. Different periodic means exclude cohomology to a constant;
passing to future coordinates and then to the unstable slice gives the asserted dimension
\cite[Theorem~7.1 and proof of Theorem~4.2]{BarSch}.

Through each of these irregular points draw a short local stable arc in the open disk. If $y$ lies
on the arc through $x$, then $A(F^jy)-A(F^jx)\to0$, so the difference of their averages tends to
zero. The whole arc is therefore irregular for $A$ under $F$, and hence for the action under
$\varphi$: the return averages divided by $m$ are precisely the original averages at times $mn$. The
union of the arcs has dimension at least $1+d^u(K)$. For clarity, the geometric fact used here is
the stable-holonomy estimate in \cite[proof of Proposition~3.1 and Remark~3.4]{BNRR}. In a local
product box the map which sends a point on an arc to its stable coordinate and the foot of that arc
on the unstable slice is H\"older of every exponent $\alpha<1$, after shrinking the box if
necessary. This estimate applies because the unstable bundle is one-dimensional. Its image contains
the product of an interval with the irregular slice; thus the union has dimension at least
$\alpha(1+d^u(K))$. Letting $\alpha$ tend to one gives \eqref{eq:dim-sat}. The extra dimension comes
from entire stable arcs in the disk, including points outside $K$.

To estimate the unstable slice, fix $0<\epsilon<h_\mu(\varphi)$. In the construction of
Lemma~\ref{lem:interior} use the measure $\mu$ and Gelfert's approximation with target entropy
$h_\mu(\varphi)$. Parts~(iii), (iv) and (vi) of \cite[Theorem~1]{Gelfert} allow us to take the
\emph{same} interior return horseshoe with
\[
 m^{-1}\htop(F|_K)>h_\mu(\varphi)-\epsilon,\qquad
 m^{-1}\int_K\log\|DF|_{E^u}\|\,d\nu<\chi^+(\mu)+\epsilon,
\]
where $\nu$ is the image on $K$ of the uniform Bernoulli measure of the full shift. The second
inequality follows by integrating the unstable Jacobian estimate at regular points; the unstable
Jacobian is the norm on a surface. The measure $\nu$ has entropy $h_\nu(F)=\htop(F|_K)$.

By the unstable dimension formula for surface horseshoes \cite{McM}, $d^u(K)$ is the zero of the
pressure function $t\mapsto P(F|_K,-t\log\|DF|_{E^u}\|)$. Evaluating the variational principle at
$\nu$ gives
\[
 d^u(K)\ \ge\ \frac{h_\nu(F)}{\int_K\log\|DF|_{E^u}\|\,d\nu}
 \ >\ \frac{h_\mu(\varphi)-\epsilon}{\chi^+(\mu)+\epsilon}.
\]
Together with \eqref{eq:dim-sat}, this gives \eqref{eq:dimension} as $\epsilon\downarrow0$. The
entropy variational principle supplies a measure $\mu$ of positive entropy whenever
$\htop(\varphi)>0$.

Finally let $\sigma=\omega_0/\pi$ be normalized area and suppose that $h_\sigma(\varphi)>0$. Pesin's
entropy formula gives equality between $h_\sigma(\varphi)$ and the integral of the sum of the
positive exponents, counted with multiplicity \cite[Supplement~S]{KH}. Under ergodic decomposition
the two sides are the integrals of the corresponding component quantities. Ruelle's inequality holds
on each component, so equality holds on almost every component. At least one of these has positive
entropy; there is just one positive exponent there, and $h_\mu(\varphi)=\chi^+(\mu)$.
Equation~\eqref{eq:dimension} gives the lower bound two, which is also the dimension of the ambient
disk.
\end{proof}

\section{A linked twist map with exact computations}\label{sec:linked}

The purpose of this section is to exhibit a smooth compactly supported area-preserving disk
diffeomorphism for which everything can be computed: the horseshoe is constructed directly, without
appealing to Katok's theorem, the two periodic points with different actions are fixed points, and
their actions, as well as the Calabi invariant of the map, are given by explicit integrals. This is
the example which started the paper, and it also shows that the phenomenon is not tied to a
particular value of the Calabi invariant.

\subsection{The annuli and the twists}

Fix $\ell:=1/10$, $b:=3\ell$, and the two centers $c_1:=(\ell,0)$, $c_2:=(-\ell,0)$. Let
\begin{equation}\label{eq:radii}
 w\in(0,\ell/2),\qquad a:=b-w ,
\end{equation}
and consider the annuli
\[
A_i:=\{z\in\R^2 : a\le r_i(z)\le b\} ,\qquad r_i(z):=|z-c_i| ,\qquad i=1,2 .
\]
Since $b+\ell=4\ell$, both annuli are contained in
$\overline{B}(0,4\ell)\subset\operatorname{int}\D$. The two components of $A_1\cap A_2$ in the upper
and lower half-planes are denoted by $S_+$ and $S_-$. For $(r,s)\in[a,b]^2$ one has $|r-s|\le
b-a=w<\ell/2<2\ell$ and $r+s\ge 2a>2\ell$, so the two circles of radii $r$ and $s$ around $c_1$ and
$c_2$ meet in exactly one point of each half-plane. On the upper half-plane the point is
\begin{equation}\label{eq:radius-coordinates}
 q(r,s)=\Bigl(\frac{s^2-r^2}{4\ell},\ \sqrt{r^2-\Bigl(\frac{s^2-r^2}{4\ell}-\ell\Bigr)^2}\Bigr) .
\end{equation}
The map $q$ is a smooth coordinate chart on a neighbourhood of the square $Q_*:=[5\ell/2,3\ell]^2$,
which contains $Q_w:=[a,b]^2$; note that $Q_*$ does not depend on $w$, a fact which we shall use
repeatedly to get estimates uniform in $w$. We write
\[
\Theta_i(r,s):=\arg\bigl(q(r,s)-c_i\bigr)\in(0,\pi)
\]
for the two angular coordinates of a point of the upper overlap, and we put $d:=2\ell$.
Differentiating \eqref{eq:radius-coordinates}, with $y$ denoting the second coordinate of $q$, gives
\begin{equation}\label{eq:angle-derivatives}
 \partial_s\Theta_1(r,s)=-\frac{s}{dy}<0 ,\qquad
 \partial_r\Theta_2(r,s)=\frac{r}{dy}>0 .
\end{equation}
On the compact square $Q_*$ all first derivatives of $\Theta_1$ and $\Theta_2$ are bounded, and the
two derivatives in \eqref{eq:angle-derivatives} are bounded away from zero.

Now choose profiles $g_1,g_2\in C_c^\infty((0,4\ell))$ which agree with
\begin{equation}\label{eq:profiles}
 g_1(r)=4\,\frac{r-a}{w} ,\qquad g_2(r)=2\,\frac{r-a}{w}
\end{equation}
on a neighbourhood of the interval $[a,b]$, and define the two radial twists
\[
T_i(r_i,\theta_i)=\bigl(r_i,\theta_i+2\pi g_i(r_i)\bigr) ,\qquad i=1,2 ,
\]
as well as their composition
\[
\varphi:=T_2\circ T_1 .
\]
The maps $T_i$ are smooth at the centers, where the profiles vanish, and each of them preserves the
form $r_i\,dr_i\wedge d\theta_i=\omega_0$ and has a smooth inverse, obtained by reversing the
angular shift. Hence
\begin{equation}\label{eq:support}
 T_i,\ \varphi\in\Diffc ,\qquad
 \operatorname{supp}(\varphi)\subset B(0,5\ell)=B(0,1/2) .
\end{equation}
This is the thin-annulus geometry of the linked twist maps of Devaney and of Sturman, Ottino and
Wiggins \cite{Dev,SOW}. Rather than quoting the general theory, we construct below the particular
horseshoe which we need; the construction is elementary and gives the constant itineraries
explicitly, which is what the action computation requires.

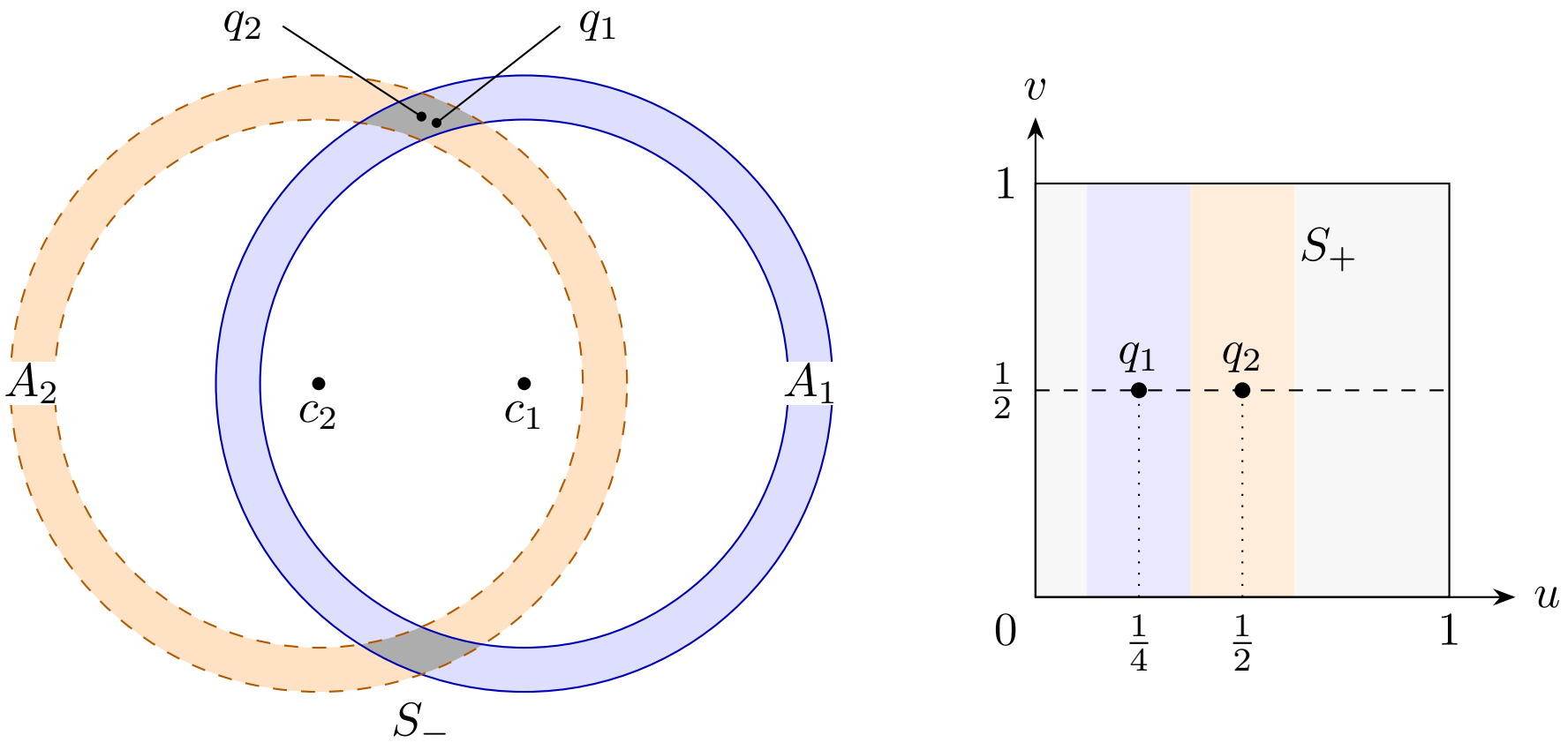
\begin{figure}[htbp]
\centering
\begin{tikzpicture}[font=\small,>=Stealth]
\begin{scope}[x=.77cm,y=.77cm]
 \def\ai{2.57}\def\bo{3}
 \fill[blue!13,even odd rule] (1,0) circle[radius=\bo] (1,0) circle[radius=\ai];
 \fill[orange!23,even odd rule] (-1,0) circle[radius=\bo] (-1,0) circle[radius=\ai];
 \begin{scope}[even odd rule]
  \clip (1,0) circle[radius=\bo] (1,0) circle[radius=\ai];
  \fill[black!32,even odd rule] (-1,0) circle[radius=\bo] (-1,0) circle[radius=\ai];
 \end{scope}
 \foreach \rad in {\ai,\bo}{
  \draw[blue!70!black] (1,0) circle[radius=\rad];
  \draw[orange!70!black,dashed] (-1,0) circle[radius=\rad];}
 \foreach \x/\name in {1/1,-1/2}{
   \fill (\x,0) circle[radius=1.4pt] node[below] {$c_{\name}$};}
 \node[fill=white,inner sep=.4pt] at (3.79,0) {$A_1$};
 \node[fill=white,inner sep=.4pt] at (-3.79,0) {$A_2$};
 \node at (0,-3.32) {$S_-$};
 \pgfmathsetmacro{\rs}{(\ai+\bo)/2}
 \foreach \j in {1,2}{
   \pgfmathsetmacro{\rf}{\ai+\j*(\bo-\ai)/4}
   \pgfmathsetmacro{\xx}{(\rs*\rs-\rf*\rf)/4}
   \pgfmathsetmacro{\yy}{sqrt(\rf*\rf-(\xx-1)*(\xx-1))}
   \coordinate (pt\j) at (\xx,\yy);
   \fill (pt\j) circle[radius=1.05pt];}
 \draw[thin] (pt1) -- (1.35,3.48) node[right] {$q_1$};
 \draw[thin] (pt2) -- (-1.35,3.48) node[left] {$q_2$};
\end{scope}
\begin{scope}[shift={(4.6,-1.6)},x=3.1cm,y=3.1cm]
 \fill[black!3] (0,0) rectangle (1,1);
 \fill[blue!9] (.125,0) rectangle (.375,1);
 \fill[orange!14] (.375,0) rectangle (.625,1);
 \draw (0,0) rectangle (1,1);
 \draw[->] (0,0)--(1.16,0) node[right] {$u$};
 \draw[->] (0,0)--(0,1.16) node[above] {$v$};
 \draw[dashed] (0,.5)--(1,.5);
 \node[left] at (0,.5) {$\tfrac12$};
 \foreach \xx/\lab/\j in {.25/{\tfrac14}/1,.5/{\tfrac12}/2}{
   \draw[dotted] (\xx,0)--(\xx,.5);
   \node[below] at (\xx,0) {$\lab$};
   \fill (\xx,.5) circle[radius=1.7pt] node[above] {$q_\j$};}
 \node[below left] at (0,0) {$0$};
 \node[below] at (1,0) {$1$}; \node[left] at (0,1) {$1$};
 \node at (.71,.84) {$S_+$};
\end{scope}
\end{tikzpicture}
\caption{Left: the two working annuli, with their width exaggerated.
The disks of support are larger. Right: the upper overlap in the
coordinates $u=(r_1-a)/w$, $v=(r_2-a)/w$. The dashed line is the
circle arc on which the second twist makes one turn. The pale vertical
bands bound the possible first radii for the two angular labels. At the two marked
points the first twist makes respectively one and two turns.}
\label{fig:linked}
\end{figure}

Figure~\ref{fig:linked} shows the annuli and the two points which we shall identify as fixed points
of the return dynamics. The right panel records their radii; the next proposition is needed to put
them in the same horseshoe.

\subsection{A direct construction of the horseshoe}

\begin{proposition}\label{lem:smooth}
For all sufficiently small $w>0$ the map $\varphi=T_2\circ T_1$ has a compact locally maximal
uniformly hyperbolic set $K\subset S_+$ on which it is conjugate to the full shift on the two
symbols $\{1,2\}$. The constant itineraries give fixed points $q_1,q_2$ of $\varphi$ with
\begin{equation}\label{eq:fixed-radii}
 r_1(q_\nu)=a+\frac{\nu w}{4} ,\qquad
 r_2(q_\nu)=a+\frac{w}{2} ,\qquad \nu=1,2 .
\end{equation}
Both points are fixed by each individual twist.
\end{proposition}

\begin{proof}
\emph{The symbolic coding.} Fix an itinerary $\mathbf n=(n_j)_{j\in\Z}\in\{1,2\}^{\Z}$ and look for an orbit $z_j=q(r_j,s_j)$ whose image under the first twist is $T_1z_j=q(r_j,s_{j+1})$ and whose image under the second is $T_2q(r_j,s_{j+1})=z_{j+1}$. The first twist carries the angular label $n_j$ of the itinerary and the second carries the label $1$. Since a twist preserves the radius which it rotates and shifts the corresponding angle by $2\pi g_i$ of that radius, the two requirements are equivalent to the system
\begin{align}
 r_j&=a+\frac w4\Bigl[n_j+\frac{\Theta_1(r_j,s_{j+1})-\Theta_1(r_j,s_j)}{2\pi}\Bigr],\label{eq:sequence-first}\\
 s_j&=a+\frac w2\Bigl[1+\frac{\Theta_2(r_j,s_j)-\Theta_2(r_{j-1},s_j)}{2\pi}\Bigr].\label{eq:sequence-second}
\end{align}
For example, the first twist satisfies
\[
 2\pi g_1(r_j)=2\pi n_j+\Theta_1(r_j,s_{j+1})-\Theta_1(r_j,s_j).
\]
Solving for $r_j$ gives \eqref{eq:sequence-first}. Equation~\eqref{eq:sequence-second} describes the
second twist in the preceding transition, from $z_{j-1}$ to $z_j$.

Let $Q_w:=[a,b]^2$ and let $P_{\mathbf n}$ be the operator on the complete space of bi-infinite
sequences with values in $Q_w$, endowed with the supremum metric, which maps $(r_j,s_j)_{j\in\Z}$ to
the sequence defined by the right-hand sides of \eqref{eq:sequence-first} and
\eqref{eq:sequence-second}. The angular differences which occur there have absolute value less than
$\pi$, so every value of $P_{\mathbf n}$ lies in the strict bands
\begin{equation}\label{eq:bands}
 a+\frac w8<r_j<a+\frac{5w}{8} ,\qquad
 a+\frac w4<s_j<a+\frac{3w}{4} ;
\end{equation}
in particular $P_{\mathbf n}$ maps the space into itself. Let $M$ be a Lipschitz constant for
$\Theta_1$ and $\Theta_2$ on the fixed square $Q_*$. Each angular difference is Lipschitz with
constant at most $2M$ in the supremum metric, so
\[
\operatorname{Lip}(P_{\mathbf n})\le\eta:=\frac{wM}{2\pi}<1
\]
after decreasing $w$, uniformly in $\mathbf n$. The contraction principle gives a unique solution of
\eqref{eq:sequence-first}--\eqref{eq:sequence-second}.

\emph{Conjugacy.} The radius and the angle modulo $2\pi$ determine each image point, so the equations just solved give $\varphi z_j=z_{j+1}$. Put $h(\mathbf n)=z_0$. From $z_0$ we recover its full orbit, hence its radii at every time; the first angle equation then recovers $n_j$ at every time. Thus $h$ is injective. Uniqueness of the solution for the shifted itinerary gives $\varphi\circ h=h\circ\sigma$.

For continuity, suppose two itineraries agree on $[-L,L]$. Start both contraction iterations from
the same constant sequence in $Q_w$. After $k\le L$ steps their outputs agree on $[-L+k,L-k]$, since
each step uses only neighbouring coordinates. At step $L$ each output is within $w\eta^L$ of its own
fixed sequence in the supremum metric: the initial distance to that fixed sequence is at most the
diameter $w$ of $Q_w$ in the maximum norm. The central coordinates of the two fixed sequences
therefore differ by at most $2w\eta^L$. Composing with $q$ proves continuity of $h$. As the full
shift is compact, $h$ is a homeomorphism onto its image $K$, giving the claimed conjugacy.

\emph{Local maximality.} Let $U$ be the set of points $z\in S_+$ such that $z$, $T_1z$ and $\varphi z$ lie in the interior of $S_+$, such that the first angular label of $z$ is $1$ or $2$, and such that its second angular label equals $1$. These labels are locally constant wherever the three points stay in the upper overlap, so $U$ is open, and the bands \eqref{eq:bands} give $K\subset U$. Conversely, every full orbit which remains in $U$ produces a sequence of radii satisfying \eqref{eq:sequence-first}--\eqref{eq:sequence-second} for its itinerary of first labels, and by uniqueness that orbit lies in $K$. Hence $K=\bigcap_{j\in\Z}\varphi^j(U)$, which is the local maximality of $K$.

\emph{Hyperbolicity.} In the radius coordinates write the first transition as $(r,s)\mapsto(r,t)$ and the second as $(r,t)\mapsto(r',t)$. Differentiating the two angle equations gives
\[
DT_1=\begin{pmatrix}1&0\\ \beta_1&\kappa_1\end{pmatrix},
\qquad
DT_2=\begin{pmatrix}\kappa_2&\beta_2\\0&1\end{pmatrix} ,
\]
where
\begin{align*}
 \kappa_1&=\frac{\partial_s\Theta_1(r,s)}{\partial_s\Theta_1(r,t)} ,&
 \beta_1&=\frac{8\pi/w+\partial_r\Theta_1(r,s)-\partial_r\Theta_1(r,t)}{\partial_s\Theta_1(r,t)} ,\\
 \kappa_2&=\frac{\partial_r\Theta_2(r,t)}{\partial_r\Theta_2(r',t)} ,&
 \beta_2&=\frac{4\pi/w+\partial_s\Theta_2(r,t)-\partial_s\Theta_2(r',t)}{\partial_r\Theta_2(r',t)} .
\end{align*}
The bounds on the fixed square $Q_*$ and the signs \eqref{eq:angle-derivatives} give constants
$\kappa_*,\kappa^*,c_*,C_*>0$, independent of the small parameter $w$, such that
\[
\kappa_*\le\kappa_i\le\kappa^* ,\qquad
\beta_1\le-\frac{c_*}{w} ,\qquad
\beta_2\ge\frac{c_*}{w} ,\qquad
|\beta_i|\le\frac{C_*}{w} .
\]
At every point of $K$ the derivative of the composition is
\[
D\varphi=
\begin{pmatrix}
 \kappa_2+\beta_2\beta_1&\beta_2\kappa_1\\
 \beta_1&\kappa_1
\end{pmatrix} .
\]
Consider the horizontal cone $C^u=\{|v_2|\le|v_1|\}$ and the vertical cone $C^s=\{|v_1|\le|v_2|\}$
in these coordinates. For $v\in C^u$ put $t_v:=\beta_1v_1+\kappa_1v_2$. Then
\[
|t_v|\ge\bigl(|\beta_1|-\kappa^*\bigr)|v_1| ,\qquad
\bigl|(D\varphi v)_1\bigr|\ge\beta_2|t_v|-\kappa^*|v_1| ,
\]
and for sufficiently small $w$ these inequalities show that $D\varphi\,C^u$ is contained in the cone
$\{|v_2|\le|v_1|/2\}$ and that $\|D\varphi v\|_\infty\ge2\|v\|_\infty$ for $v\in C^u$. For the
inverse derivative we use
\[
(D\varphi)^{-1}=\frac1{\kappa_1\kappa_2}
\begin{pmatrix}
 \kappa_1&-\beta_2\kappa_1\\
 -\beta_1&\kappa_2+\beta_2\beta_1
\end{pmatrix} .
\]
If $v\in C^s$ and $h_v:=v_1-\beta_2v_2$, then $|h_v|\ge(\beta_2-1)|v_2|$, while the numerator of the
second coordinate has absolute value at least $|\beta_1||h_v|-\kappa^*|v_2|$. Since the positive
factor $\kappa_1\kappa_2$ is bounded above and below independently of $w$, a further decrease of $w$
gives $(D\varphi)^{-1}C^s\subset\{|v_1|\le|v_2|/2\}$ and the expansion of the inverse by at least
$2$ on $C^s$. The uniform cone criterion \cite[Chapter~6]{KH} then proves that $K$ is hyperbolic.
Because the radius chart and its inverse have bounded derivatives on the fixed square, the same
conclusion holds in Euclidean coordinates.

\emph{The fixed points.} For a constant itinerary $n_j=\nu$ the uniqueness of the solution and the shift invariance of the construction force both radii to be constant. The angular differences in \eqref{eq:sequence-first} and \eqref{eq:sequence-second} vanish, and the two equations reduce to \eqref{eq:fixed-radii}. The angular shifts at $q_\nu$ are then $2\pi\nu$ and $2\pi$, so each twist fixes the point.
\end{proof}

In the statement, \emph{sufficiently small} means that $w<\ell/2$, that the contraction bound
$wM/(2\pi)<1$ holds, and that the cone inequalities displayed in the proof hold. Each of these
conditions follows from estimates on the fixed square $Q_*$, so they define a nonempty interval of
parameters. They do not depend on how the profiles $g_1$ and $g_2$ are extended outside $[a,b]$, a
point which will matter in \S\ref{sec:calabi}.

The picture in Figure~\ref{fig:linked} can now be read dynamically. For first label $\nu$,
equation~\eqref{eq:sequence-first} gives $|u-\nu/4|<1/8$. These are the two vertical bands in the
figure; they are bounds on the allowed radii, not a drawing of the invariant Cantor set. Both
constant itineraries have $v=1/2$. Thus the second twist makes one turn at either point, while the
first twist makes one turn at $q_1$ and two at $q_2$. This is exactly the distinction that will
survive in the action calculation.

\subsection{The rectangle in this horseshoe}

Relabel the symbols by $0$ and $1$, with $0$ denoting the former symbol $1$, so that $h(\bar
0)=q_1$. For a large integer $L$ take the four sequences which are zero except at the positions
indicated below:
\[
\begin{array}{c|c|c}
 \text{point} & \text{positions carrying a }1 & \text{local relation}\\ \hline
 x_0=h(\bar 0) & \varnothing & x_0=q_1\\
 x_1 & \{-L\} & x_1\in W^s_\loc(x_0)\\
 x_3 & \{L\} & x_3\in W^u_\loc(x_0)\\
 x_2 & \{-L,L\} & x_2\in W^u_\loc(x_1)\cap W^s_\loc(x_3)
\end{array}
\]
All four points belong to $K$. The quantitative continuity estimate in the proof of
Proposition~\ref{lem:smooth} puts them in a common product neighbourhood as soon as $L$ is large.
Equal future coordinates give the stable relations and equal past coordinates give the unstable
ones, and the same estimate applied after shifting the sequences gives the exponential convergence
which is required by the definition of the local manifolds. The ambient arcs through these points
therefore form the rectangle of Lemma~\ref{lem:rectangle}. Note that the four points are all
homoclinic to $q_1$, and that different local pieces of a global manifold can return to this
neighbourhood: the sides of the rectangle are arcs of the stable and unstable manifolds of the
composition $\varphi$, and not arcs of circles associated with the individual twists. The area
enclosed belongs to the ambient disk, and no positive area of $K$ itself is required.

\subsection{The exact actions of the two fixed points}

Set $R:=4\ell$ and define the radial Hamiltonians
\begin{equation}\label{eq:radial}
 H_i(r):=2\pi\int_r^R s\,g_i(s)\,ds ,\qquad 0\le r\le R .
\end{equation}
Extend $H_i$ by zero for $r\ge R$. Since $H_i'(r)=-2\pi r g_i(r)$, the convention \eqref{eq:sign}
gives $X_{H_i}=2\pi g_i(r_i)\partial_{\theta_i}$, whose time-one map is exactly $T_i$. The function
$H_i(r_i(z))$ is smooth at $c_i$, being constant near that point, and it is compactly supported in
$B(c_i,R)\subset\operatorname{int}\D$. We also use the smooth centered primitives
\[
\lambda_i:=\tfrac12\bigl((x-c_{i,x})\,dy-y\,dx\bigr)=\tfrac12r_i^2\,d\theta_i .
\]
Formula \eqref{eq:ham-action} then gives
\begin{equation}\label{eq:radial-action}
 a_{T_i,\lambda_i}(z)=B_i\bigl(r_i(z)\bigr) ,\qquad
 B_i(r):=\pi r^2g_i(r)+H_i(r) .
\end{equation}
This can also be checked directly: $B_i'(r)=\pi r^2g_i'(r)$, while $T_i^*\lambda_i-\lambda_i=\pi
r_i^2g_i'(r_i)\,dr_i$, with the required boundary normalization, since $g_i$ vanishes near the outer
boundary of its support.

\begin{proposition}\label{prop:gap}
The actions of the two fixed points of $K$ satisfy
\begin{equation}\label{eq:gap}
 a_\varphi(q_2)-a_\varphi(q_1)
 =\frac{4\pi}{3w}\Bigl[\Bigl(a+\frac w2\Bigr)^3-\Bigl(a+\frac w4\Bigr)^3\Bigr]
 =\pi\Bigl(a^2+\frac34aw+\frac7{48}w^2\Bigr)>0 .
\end{equation}
Here $a_\varphi(q_\nu)$ denotes the action of the compactly supported class of $\varphi$ with any
primitive, which by \eqref{eq:periodic-mean} is also the asymptotic action at the fixed point
$q_\nu$.
\end{proposition}

\begin{proof}
By \eqref{eq:profiles} and Proposition~\ref{lem:smooth} we have $g_1(r_1(q_\nu))=\nu$ and
$g_2(r_2(q_\nu))=1$. Hence the angular shifts at $q_\nu$ are $2\pi\nu$ and $2\pi$, and
$T_1(q_\nu)=T_2(q_\nu)=q_\nu$. The action of each factor at a fixed point of that factor is
independent of the primitive, by \eqref{eq:primitive}; when applying the cocycle identity
\eqref{eq:cocycle} we may therefore compute the two summands with their respective centered
primitives, which gives
\begin{equation}\label{eq:fixed-action}
 a_\varphi(q_\nu)
 =B_1\Bigl(a+\frac{\nu w}{4}\Bigr)+B_2\Bigl(a+\frac w2\Bigr) .
\end{equation}
The second summand is the same for the two points. On $[a,b]$ the profile $g_1$ is affine, so
$B_1'(r)=4\pi r^2/w$ there, and consequently
\[
a_\varphi(q_2)-a_\varphi(q_1)
=\frac{4\pi}{w}\int_{a+w/4}^{a+w/2}r^2\,dr ,
\]
which is the first identity in \eqref{eq:gap}. Expanding the difference of cubes gives the second one.
\end{proof}

The individual values in \eqref{eq:fixed-action} are also given exactly by \eqref{eq:radial} and
\eqref{eq:radial-action}. The parts of those integrals which lie outside the working annuli
contribute constants that cancel in the difference, so \eqref{eq:gap} holds for every choice of
smooth extensions of the profiles satisfying \eqref{eq:profiles}: the composition already has
unequal actions at these two common fixed points, and no perturbation is needed to produce the gap.

\begin{corollary}\label{cor:explicit}
For the linked twist map $\varphi$ there exists $z\in K$ such that the averages
$a_{\varphi^n,\lambda}(z)/n$ have as their set of subsequential limits exactly the interval
$[A_-,A_+]$, where
\[
 A_-:=a_\varphi(q_1)<a_\varphi(q_2)=:A_+ .
\]
The same point $z$ works for every primitive $\lambda$.
\end{corollary}

\begin{proof}
Here $m=1$. Apply \eqref{eq:action-interval} to the fixed points $q_1,q_2$ in
the horseshoe of Proposition~\ref{lem:smooth}; their actions are ordered by
\eqref{eq:gap}. Changing the primitive adds a coboundary by
\eqref{eq:primitive}, so it does not change the accumulation set for this $z$.
\end{proof}

In this example neither the inequality of the two actions nor the membership of the two fixed points
in $K$ is obtained by perturbation or by approximation: Proposition~\ref{lem:smooth} constructs the
invariant set directly for the smooth radial profiles, and the two actions are computed for those
same profiles.

\subsection{The Calabi invariant and the extremal actions}\label{sec:calabi}

We use the notation $C$ of \eqref{eq:calabi-definition}. The computation below uses the centered
primitive of each twist and then the homomorphism property; it is the classical computation of the
Calabi invariant of a twist, included here because it shows how much freedom is left in the
profiles.

\subsubsection{Computation and dependence on the cutoffs}

\begin{proposition}\label{prop:calabi}
For $\varphi=T_2\circ T_1$ as above,
\begin{equation}\label{eq:calabi-profile}
 C(\varphi)=4\pi^2\int_0^R r^3\bigl(g_1(r)+g_2(r)\bigr)\,dr .
\end{equation}
More explicitly,
\begin{equation}\label{eq:calabi-split}
 C(\varphi)=\frac{24\pi^2}{w}
 \Bigl(\frac{b^5-a^5}{5}-a\,\frac{b^4-a^4}{4}\Bigr)
 +C_{\mathrm{cut}} ,
\end{equation}
where
\[
C_{\mathrm{cut}}:=4\pi^2\Bigl(\int_0^a+\int_b^R\Bigr)
 r^3\bigl(g_1(r)+g_2(r)\bigr)\,dr .
\]
\end{proposition}

\begin{proof}
Integrating \eqref{eq:radial-action} in polar coordinates around $c_i$ gives
\begin{align*}
 C(T_i)
 &=2\pi\int_0^R r\Bigl(\pi r^2g_i(r)+2\pi\int_r^R s\,g_i(s)\,ds\Bigr)dr\\
 &=2\pi^2\int_0^R r^3g_i(r)\,dr
   +4\pi^2\int_0^R s\,g_i(s)\Bigl(\int_0^s r\,dr\Bigr)ds\\
 &=4\pi^2\int_0^R r^3g_i(r)\,dr .
\end{align*}
Adding the two identities and using the homomorphism property gives \eqref{eq:calabi-profile}. On
$[a,b]$ we have $g_1+g_2=6(r-a)/w$, which gives \eqref{eq:calabi-split}.
\end{proof}

Thus the annular geometry and the two twist powers do not determine a numerical Calabi invariant:
the cutoff profiles do. The following proposition shows that this freedom is complete, and that it
can be used without altering anything that happens on the horseshoe.

\begin{proposition}\label{prop:prescribe-calabi}
Given profiles $g_1,g_2$ as above and any $c\in\R$, one can modify $g_1$ only on $(b,R)$ so that the
resulting map $\widehat\varphi$ satisfies $C(\widehat\varphi)=c$. The maps $\widehat\varphi$ and
$\varphi$, and their actions for every primitive, agree on a neighbourhood of $K$; the actions at
all points which are fixed by both factors and have radii in $[a,b]$ are also unchanged.
\end{proposition}

\begin{proof}
Choose nonnegative smooth bumps $\eta_1,\eta_2$ with compact supports in two disjoint intervals of
$(b,R)$, the support of $\eta_1$ lying strictly to the left of that of $\eta_2$. Normalize them by
$\int_0^R r\eta_i(r)\,dr=1$ and set $h:=\eta_1-\eta_2$. Then
\[
\int_0^R rh(r)\,dr=0 ,\qquad
M_3:=\int_0^R r^3h(r)\,dr\ne 0 .
\]
Indeed, the two normalized third moments are averages of $r^2$ over the disjoint ordered supports,
so the first is strictly smaller than the second.

Replace $g_1$ by $g_1+th$. The first twist is unchanged on the region $r_1\le b$, and so is its
centered action there: for $r\le b$ we have $h(r)=0$ and $\int_r^R sh(s)\,ds=\int_0^Rsh(s)\,ds=0$,
whence
\[
\pi t r^2h(r)+2\pi t\int_r^R s\,h(s)\,ds=0 .
\]
The same vanishing holds for any other primitive, since the map itself is unchanged on that region,
and the second twist is unchanged everywhere. The cocycle identity therefore shows that the
compositions, and their action functions, agree on a neighbourhood of $K$, and at the stated common
fixed points. On the other hand \eqref{eq:calabi-profile} gives
\[
C(\widehat\varphi)=C(\varphi)+4\pi^2tM_3 .
\]
Taking $t=\bigl(c-C(\varphi)\bigr)/(4\pi^2M_3)$ concludes the proof. No smallness assumption on $t$
is needed: every smooth radial angular shift defines an area-preserving diffeomorphism of the disk,
and the support remains inside $B(0,1/2)$.
\end{proof}

Consequently, the explicit nonconvergence of Corollary~\ref{cor:explicit} and the winding conclusion
of Corollary~\ref{cor:sharp} occur at every prescribed Calabi invariant, including zero, and the
same point $z$ retains the entire interval $[A_-,A_+]$ of action limits.

\subsubsection{Extremal actions among the common fixed points}

The profiles are strictly increasing on $[a,b]$. For every
\[
n\in\{0,1,2,3,4\} ,\qquad m\in\{0,1,2\} ,
\]
there are exactly two points $p^{\pm}_{n,m}$, one in each half-plane, with
\[
r_1(p^{\pm}_{n,m})=a+\frac{nw}{4} ,\qquad
r_2(p^{\pm}_{n,m})=a+\frac{mw}{2} .
\]
Both twists fix these points, their angular shifts being $2\pi n$ and $2\pi m$, and conversely every
common fixed point of the two twists in $A_1\cap A_2$ is of this form. The endpoints $n=0,4$ and
$m=0,2$ are allowed because the smooth profiles agree with the affine formulas on a neighbourhood of
the closed interval $[a,b]$.

\begin{proposition}\label{prop:common-extrema}
Among the common fixed points of $T_1$ and $T_2$ in $A_1\cap A_2$, the least action is attained precisely at
\[
p^{\pm}_{0,0}=\bigl(0,\ \pm\sqrt{a^2-\ell^2}\bigr) ,
\]
and the greatest action precisely at
\[
p^{\pm}_{4,2}=\bigl(0,\ \pm\sqrt{b^2-\ell^2}\bigr) .
\]
Their values are
\begin{align}
 A_{\mathrm{low}}&=B_1(a)+B_2(a)=H_1(a)+H_2(a) ,\label{eq:low-common}\\
 A_{\mathrm{high}}&=B_1(b)+B_2(b)=6\pi b^2+H_1(b)+H_2(b) ,\label{eq:high-common}
\end{align}
and
\begin{equation}\label{eq:common-range}
 A_{\mathrm{high}}-A_{\mathrm{low}}
 =\frac{2\pi}{w}\bigl(b^3-a^3\bigr)=2\pi\bigl(a^2+ab+b^2\bigr) .
\end{equation}
\end{proposition}

\begin{proof}
As in \eqref{eq:fixed-action},
\[
a_\varphi(p^{\pm}_{n,m})=B_1\Bigl(a+\frac{nw}{4}\Bigr)+B_2\Bigl(a+\frac{mw}{2}\Bigr) .
\]
On $[a,b]$ we have $B_1'(r)=4\pi r^2/w>0$ and $B_2'(r)=2\pi r^2/w>0$, so the sum is strictly
increasing in each of $n$ and $m$, which proves the extremal assertions. Its total increase is
$(6\pi/w)\int_a^br^2dr$, which is \eqref{eq:common-range}.
\end{proof}

These are extrema within the specified family, and not a statement about the whole fixed-point set,
nor about all periodic mean actions. In particular $q_1=p^+_{1,1}$ and $q_2=p^+_{2,1}$ lie strictly
between these bounds, while the four extremal points need not belong to the selected two-symbol
horseshoe.

For completeness, let us describe the other fixed points of the composition. If $p=(x,y)$ is fixed
by $\varphi$ and $u:=T_1(p)$, then $u$ and $p$ have the same distance to both centers, so either
$u=p$, which gives a common fixed point of the two twists, or $u=(x,-y)$. In the second case
$y\ne0$, and with the signed polar angles $\theta_i=\arg(p-c_i)$ the equations read
\[
g_1(r_1)=N-\frac{\theta_1}{\pi} ,\qquad
g_2(r_2)=M+\frac{\theta_2}{\pi} ,\qquad N,M\in\Z ,
\]
and the action is
\begin{equation}\label{eq:reflected-action}
 a_\varphi(p)=B_1(r_1)+B_2(r_2)-2\ell y .
\end{equation}
Indeed $\lambda_1-\lambda_2=-\ell\,dy$ for the present ordering of the centers, so the
primitive-change term for the second twist is $-\ell(y(p)-y(u))=-2\ell y$. Formula
\eqref{eq:reflected-action}, together with the common fixed points and the chosen profiles, gives
the additional candidates for a comparison of global fixed-point actions. Points outside both disks
$B(c_i,R)$ are fixed with action zero, by \eqref{eq:radial}--\eqref{eq:radial-action}. A
determination of the global extrema would require control of these additional candidates and, for
the extremal asymptotic actions, of the non-fixed invariant orbits as well.

\subsubsection{The centers and the fixed region near the boundary}

A center is fixed by its own radial twist, but it need not be fixed by the other one. The distance
between $c_1$ and $c_2$ is $2\ell$, and since $a>2\ell$ we may impose the additional condition
\begin{equation}\label{eq:center-cutoff}
 g_i(r)=0\quad\mbox{for } 0\le r\le 2\ell+\varepsilon_0 ,
\qquad 0<\varepsilon_0<a-2\ell .
\end{equation}
This is compatible with \eqref{eq:profiles}, and it makes both centers common fixed points. More
generally, both maps are then the identity on a neighbourhood of the segment joining the centers,
where their common action is
\begin{equation}\label{eq:center-action}
 A_{\mathrm{cent}}=H_1(0)+H_2(0)
 =2\pi\int_0^R r\bigl(g_1(r)+g_2(r)\bigr)\,dr .
\end{equation}
For instance, at $c_1$ the first contribution is $H_1(0)$ and the second is $H_2(2\ell)=H_2(0)$,
because $g_2$ vanishes on $[0,2\ell]$. Thus a region which is fixed by the time-one map may well
have nonzero action, which is worth stressing: the action of a fixed point is not an attribute of
the point alone.

The comparison with the lowest action among the common fixed points in the working annuli is
\begin{equation}\label{eq:center-low}
 A_{\mathrm{cent}}-A_{\mathrm{low}}
 =2\pi\int_0^a r\bigl(g_1(r)+g_2(r)\bigr)\,dr ,
\end{equation}
so that the positivity of $A_{\mathrm{cent}}$ is a property of the chosen profiles and not a
consequence of being a center. One natural choice is
\[
g_1(r)=\frac{4(r-a)}{w}\,\chi(r) ,\qquad
g_2(r)=\frac{2(r-a)}{w}\,\chi(r) ,
\]
where $0\le\chi\le 1$ is smooth, compactly supported in $(0,R)$, equal to one near $[a,b]$, and zero
on $[0,a-\delta]$ for a small $\delta>0$ with $a-\delta>2\ell+\varepsilon_0$. The profiles are then
negative immediately below $a$ and nonnegative above $a$; the negative inner integral has
arbitrarily small magnitude when $\delta$ is small, whereas the integral over $[a,b]$ is strictly
positive. We can therefore arrange
\begin{equation}\label{eq:action-order}
 0<A_{\mathrm{cent}}<A_{\mathrm{low}}
 <a_\varphi(q_1)<a_\varphi(q_2)<A_{\mathrm{high}} .
\end{equation}
On the other hand every point outside the two disks $B(c_i,R)$ has action zero, including a
neighbourhood of $\partial\D$, so the centers in \eqref{eq:action-order} do not minimize the action
even among the fixed points of the disk map. The zero-first-moment modification of
Proposition~\ref{prop:prescribe-calabi} preserves \eqref{eq:center-action} and all the comparisons
\eqref{eq:action-order}, although it may create additional fixed points with other actions.

\subsubsection{What the computation says about the global extrema}

For a fixed smooth map $\varphi$, the intrinsic extremal mean actions are
\[
\beta_-(\varphi):=\min_{\mu\in\MC_\varphi(\D)}\int a_{\varphi,\lambda}\,d\mu ,\qquad
\beta_+(\varphi):=\max_{\mu\in\MC_\varphi(\D)}\int a_{\varphi,\lambda}\,d\mu ,
\]
where $\MC_\varphi(\D)$ is the space of $\varphi$-invariant Borel probability measures on the disk.
The extrema are attained by the compactness of that space, and the ergodic decomposition supplies
ergodic extremizers. The values do not depend on $\lambda$, since invariant measures integrate
coboundaries to zero. For every $z\in\D$ both the lower and the upper action limits lie in
$[\beta_-,\beta_+]$: a convergent subsequence of empirical measures is invariant and realizes the
corresponding subsequential action limit. Conversely, generic points of the ergodic extremizers
realize the endpoints as asymptotic actions.

In the present example, the fixed region near the centers, the common fixed points, and the normalized area measure give
\[
\beta_-\le\min\Bigl\{0,A_{\mathrm{cent}},A_{\mathrm{low}},\frac{C(\varphi)}{\pi}\Bigr\} ,\qquad
\beta_+\ge\max\Bigl\{0,A_{\mathrm{cent}},A_{\mathrm{high}},\frac{C(\varphi)}{\pi}\Bigr\} ,
\]
when \eqref{eq:center-cutoff} is imposed. These are bounds, and not an evaluation of the global
extrema: their exact determination would require the full cutoff profiles and a control of the other
invariant orbits, including the reflected branch \eqref{eq:reflected-action}. In particular,
prescribing $C(\varphi)$ while keeping the displayed fixed-point actions unchanged cannot keep both
global extrema fixed as the prescribed Calabi invariant ranges over all real numbers.

\section{Winding and the necessity of an exceptional set}\label{sec:winding}

The asymptotic action of a compactly supported disk diffeomorphism is related to the asymptotic
winding of pairs of points, this being the two-dimensional instance of the relation between action
and linking \cite{BS,BHS}. In this last section we deduce from Theorem~\ref{thm:main} that the
exceptional set of that relation cannot in general be removed, which is the precise sense in which
the conclusion of Theorem~\ref{thm:main} is stronger than the almost-everywhere existence which
Birkhoff's theorem provides.

For $x\ne y$ let $W_\varphi(x,y)$ be the total change of argument, divided by $2\pi$, of the path
\[
t\longmapsto \varphi^t(y)-\varphi^t(x) ,\qquad 0\le t\le 1 ,
\]
where $\varphi^t$ is a compactly supported Hamiltonian isotopy from the identity to
$\varphi\in\Diffc$. This real-valued winding does not depend on the choice of such an isotopy, see
\cite[Section~2.2]{BS}. Its asymptotic version is
\[
W_\varphi^\infty(x,y):=\lim_{n\to\infty}\frac{W_{\varphi^n}(x,y)}{n} ,
\]
whenever the limit exists. In the integrals which follow the first argument is fixed and the
diagonal is omitted, which is a set of area zero and therefore irrelevant.

\subsection{The finite-time estimate and fixed points}

The winding is a cocycle,
\begin{equation}\label{eq:winding-cocycle}
 W_{\psi\circ\varphi}(x,y)
 =W_\varphi(x,y)+W_\psi\bigl(\varphi(x),\varphi(y)\bigr) ,
\end{equation}
and it is bounded off the diagonal. Indeed, if $X_t$ generates the isotopy, the absolute angular
velocity of the relative displacement is bounded by a Lipschitz constant of $X_t$, so that
\[
M_\varphi:=\sup_{x\ne y}|W_\varphi(x,y)|<\infty .
\]
Iterating \eqref{eq:winding-cocycle} gives, for $x\ne y$ and $n\ge1$,
\begin{equation}\label{eq:winding-bound}
 \Bigl|\frac{W_{\varphi^n}(x,y)}{n}\Bigr|\le M_\varphi .
\end{equation}

Set
\[
J_n(x):=\frac1n\int_\D W_{\varphi^n}(x,y)\,\omega_0(y) .
\]
The finite-time comparison in the proof of \cite[Theorem~1.1]{BS} states that, for a fixed primitive
$\lambda$, there is a constant $C_\lambda$, independent of $x$ and of $n$, such that
\begin{equation}\label{eq:finite-winding}
 \Bigl|\frac{a_{\varphi^n,\lambda}(x)}{n}-J_n(x)\Bigr|\le\frac{C_\lambda}{n} .
\end{equation}
It follows there from the intersection formula for the action together with the uniform bound which
compares intersection and winding numbers, and it applies in particular at the points where the
asymptotic action does not exist.

\begin{proposition}\label{prop:windingfixed}
For every fixed point $p$ of $\varphi\in\Diffc$,
\[
a_\varphi^\infty(p)=a_\varphi(p)=\int_\D W_\varphi(p,y)\,\omega_0(y) .
\]
\end{proposition}

\begin{proof}
Since $\varphi(p)=p$, the cocycle identity and the area preservation of $\varphi$ give, for every $n\ge1$,
\[
J_n(p)=\frac1n\sum_{j=0}^{n-1}\int_\D W_\varphi\bigl(p,\varphi^j(y)\bigr)\omega_0(y)
=\int_\D W_\varphi(p,y)\,\omega_0(y) .
\]
On the other hand $a_{\varphi^n,\lambda}(p)/n=a_\varphi(p)$. Letting $n\to\infty$ in
\eqref{eq:finite-winding} gives the claim.
\end{proof}

\subsection{Direct evaluation for a radial twist}

In the present example the winding integral can be evaluated without appealing to
Proposition~\ref{prop:windingfixed}, which provides an independent check of the action computation.
Let
\[
T\bigl(c+se^{i\theta}\bigr)=c+se^{i(\theta+2\pi g(s))}
\]
be a smooth radial twist with $g$ supported in $[0,R)$ and
$\overline{B(c,R)}\subset\operatorname{int}\D$. Suppose that $p=c+re^{i\theta_p}$ with $0<r<R$ and
$g(r)=m\in\Z$, so that $T(p)=p$.

\begin{lemma}\label{lem:radial-winding}
For $0<s<R$ and $s\ne r$,
\begin{equation}\label{eq:angular-average}
 \frac1{2\pi}\int_0^{2\pi}W_T\bigl(p,c+se^{i\theta}\bigr)\,d\theta
 =\begin{cases}
 m ,& s<r ,\\
 g(s) ,& s>r .
 \end{cases}
\end{equation}
Consequently,
\begin{equation}\label{eq:radial-winding-integral}
 \int_\D W_T(p,y)\,\omega_0(y)
 =\pi r^2m+2\pi\int_r^R s\,g(s)\,ds .
\end{equation}
\end{lemma}

\begin{proof}
Use the radial isotopy whose angular shift is $2\pi tg(s)$. The relative displacement is
\[
se^{i(\theta+2\pi g(s)t)}-re^{i(\theta_p+2\pi mt)} .
\]
If $s<r$, factor out $-re^{i(\theta_p+2\pi mt)}$. The remaining factor,
\[
1-\frac sr\,e^{i(\theta-\theta_p+2\pi(g(s)-m)t)} ,
\]
has a continuous $2\pi$-periodic argument in the displayed angle, because $s/r<1$, and the change of
that argument between $t=0$ and $t=1$ has zero average in $\theta$. The first factor contributes $m$
turns. If $s>r$, factor out $se^{i(\theta+2\pi g(s)t)}$ instead; the same argument, now with the
ratio $r/s<1$, gives $g(s)$ turns after averaging in $\theta$. This is \eqref{eq:angular-average}.

For $|y-c|\ge R$ the point $y$ is stationary and lies outside the closed curve described by $p$,
which is closed because $m$ is an integer, so the winding of that trajectory around $y$ is zero.
Integrating \eqref{eq:angular-average} in polar coordinates over $B(c,R)$ gives
\eqref{eq:radial-winding-integral}, the omitted circle $s=r$ being of area zero.
\end{proof}

Apply the lemma to $T_1$ and $T_2$ at $q_\nu$. Since both twists fix $q_\nu$, the cocycle identity
\eqref{eq:winding-cocycle} and the substitution $u=T_1(y)$, which preserves area, give
\begin{align*}
 \int_\D W_\varphi(q_\nu,y)\,\omega_0(y)
 &=\int_\D W_{T_1}(q_\nu,y)\,\omega_0(y)
   +\int_\D W_{T_2}(q_\nu,u)\,\omega_0(u)\\
 &=B_1\Bigl(a+\frac{\nu w}{4}\Bigr)+B_2\Bigl(a+\frac w2\Bigr) .
\end{align*}
Thus angular averaging recovers exactly \eqref{eq:fixed-action} and the positive gap \eqref{eq:gap},
which is a direct verification of the action computation by a different route.

At the center $p=c$ of a radial twist the same isotopy gives $W_T(c,c+se^{i\theta})=g(s)$ directly, and consequently
\[
\int_\D W_T(c,y)\,\omega_0(y)=2\pi\int_0^R s\,g(s)\,ds=H(0) .
\]
Under \eqref{eq:center-cutoff}, use this identity for a twist at its own center and
\eqref{eq:radial-winding-integral} with $r=2\ell$ and $m=0$ for the other twist. Their sum gives the
central value \eqref{eq:center-action}. A stationary center can therefore have positive action
because the other points move around it. For a fixed point which is sufficiently close to
$\partial\D$, on the contrary, the asymptotic winding with every other point vanishes: the moving
trajectories stay in $B(0,1/2)$, on which their argument relative to that fixed point has a bounded
single-valued lift. The integral of the one-step winding is then zero as well, by
Proposition~\ref{prop:windingfixed}, although individual one-step windings may be nonzero real
numbers.

\subsection{A consequence for every irregular point}

\begin{corollary}\label{cor:sharp}
Let $\varphi\in\Diffc$ and let $z\in\Irr(\varphi)$. Then $J_n(z)$ does not converge, and it has the
same subsequential limits as $a_{\varphi^n,\lambda}(z)/n$. Moreover the set
\[
E_z:=\Bigl\{y\in\D\setminus\{z\} :
 \frac{W_{\varphi^n}(z,y)}{n}\ \mbox{does not converge}\Bigr\}
\]
is measurable and has positive area. In particular, if $\htop(\varphi)>0$, the set of points $z$
with this property contains a set of full Bowen entropy. For the linked twist point of
Corollary~\ref{cor:explicit} the set of subsequential limits of $J_n(z)$ is exactly $[A_-,A_+]$.
\end{corollary}

\begin{proof}
The assertion about $J_n$ follows from \eqref{eq:finite-winding}. If $E_z$ had zero area, the
bounded functions $W_{\varphi^n}(z,\cdot)/n$ would converge almost everywhere, since they do not
converge precisely on $E_z$; the uniform bound \eqref{eq:winding-bound} and dominated convergence
would then force the convergence of their integrals, contradicting the first assertion.
Measurability follows by expressing the failure of convergence through the liminf and the limsup of
measurable functions. The entropy statement is Theorem~\ref{thm:main}.
\end{proof}

The action-winding formula \cite[Theorem~1.1]{BS} provides a set $\Omega\subset\D$ of full area,
containing every periodic point, on which
\[
a^\infty_\varphi(x)=\int_\D W^\infty_\varphi(x,y)\,\omega_0(y) .
\]
Corollary~\ref{cor:sharp} shows why this exceptional set cannot in general be removed: at every
$z\in\Irr(\varphi)$ the action limit fails to exist, and $W^\infty_\varphi(z,\cdot)$ is undefined on
a set of positive area. Hence the almost-everywhere formulation cannot in general be strengthened to
an everywhere-defined identity. This does not characterize a maximal possible $\Omega$, and it is
compatible with the almost-everywhere convergence of $W^\infty_\varphi$ on $\D\times\D$, since all
the slices exhibited here have first coordinate in $\Irr(\varphi)$, a set of area zero.

\end{document}